\documentclass[11pt]{amsart}
\usepackage{amssymb}
\usepackage{amsmath} 
\usepackage{amsthm} 
\usepackage{epsfig}
\usepackage{graphicx}
\usepackage{color}
\usepackage{transparent}
\usepackage{soul}
\usepackage{subfig}
\usepackage{wrapfig}
\usepackage[colorinlistoftodos]{todonotes}
\usepackage{mathtools}
\usepackage{tikz}
 
\numberwithin{equation}{section}

\newtheorem*{mainthmA}{Theorem A}
\newtheorem*{mainthmB}{Theorem B}

\newtheorem{thm}{Theorem}[section]
\newtheorem{lem}[thm]{Lemma}

\newtheorem{rem}[thm]{Remark}

\newtheorem{prop}[thm]{Proposition}

\newcommand{\pic}{\text{Pic}}

\newcommand{\mcg}{\operatorname{Mod}}
\newcommand{\aut}{\operatorname{Aut}}

\newcommand{\rptwo}{\mathbf{P}^2(\mathbb{R})}
\newcommand{\cptwo}{\mathbf{P}^2(\mathbb{C})}
\newcommand{\ob}{{(n_1,n_2,n_3)}}

\title[Mapping Class Factorizations and Artin Groups]{Real Rational Surface Automorphisms: \\Mapping Class Factorizations and Artin Groups}

\author{Kyounghee Kim}
\address{Department of Mathematics\\
         Florida State University\\
         Tallahassee, FL 32308}
\email{kkim6@fsu.edu}



\begin{document}
\maketitle

\begin{abstract}
We consider a family of real quadratic birational maps
of the projective plane that preserve a cuspidal cubic
and lift to automorphisms $F$ of complex rational
surfaces $X$.
The family is indexed by orbit data consisting of three
positive integers $n_1,n_2,n_3$ and a fixed cyclic
permutation. Let $N=n_1+n_2+n_3\geq 10$, so that
the Picard rank of $X$ is $N+1$.

Removing the real locus of the strict transform of the
invariant cubic from $X(\mathbb{R})$ yields an orientable
surface $\Sigma_N$ with one or two punctures.
From the orbit data, we compute the outer automorphism
of $\pi_1(\Sigma_N)\cong\mathbb{F}_N$ induced by $F^{-1}$.
For each fixed $N$, we obtain explicit Dehn twist
factorizations of all the resulting mapping classes
using a single collection $\mathcal{D}_N$ of $N$ simple
closed curves filling $\Sigma_N$ whose configuration
graph is of type $E_N$.

Furthermore, these factorizations give rise to explicit
lifts of the corresponding mapping classes to the Artin
group $A(E_N)$. We show that, under the canonical
projection to the Coxeter group $W(E_N)$, these Artin
lifts recover, up to conjugacy, the actions of $F^{-1}$
on the Picard lattices of the corresponding complex
rational surfaces.
\end{abstract}

\section{Introduction}\label{S:intro}
Let $L\in\aut(\cptwo)$ be a linear automorphism and
let $\sigma:\cptwo\dasharrow\cptwo$ be the standard
Cremona involution
\[
\sigma(x_1:x_2:x_3)=(x_2x_3:x_1x_3:x_1x_2).
\]
For suitable choices of $L$, the quadratic birational
map $f=L\circ\sigma$ lifts to an automorphism of a
rational surface obtained by blowing up finitely many
points in $\cptwo$.

Let $e_1,e_2,e_3$ denote the three coordinate points,
and let $p_i=L(e_i)$ be the image of the exceptional
line $M_i=\{x_i=0\}$ under $f$.
Suppose there exist three positive integers
$n_1,n_2,n_3$ and a permutation $\rho\in S_3$ such that
\[
f^{n_i-1}(p_i)=e_{\rho(i)},\qquad
f^j(p_i)\notin\bigcup_{k=1}^3 M_k
\quad\text{for }0\leq j\leq n_i-2,
\]
for each $i=1,2,3$.
Let
\[
P=\{f^j(p_i):0\leq j\leq n_i-1,\ i=1,2,3\}.
\]
Then $f$ lifts to an automorphism $F:X\to X$ of the
rational surface
\[
X=\operatorname{Bl}_P\cptwo.
\]
We call the data $((n_1,n_2,n_3);\rho)$ describing
the orbits of the exceptional lines the
\emph{orbit data} of $f$.

\medskip
The automorphism $F$ induces a linear action $F_*$
on the N\'eron--Severi group $\operatorname{NS}(X)$,
which is naturally isomorphic to the Picard group
of the rational surface $X$.
With respect to the geometric basis associated with
the blowups, this action is completely determined
by the orbit data of $f$ (see \cite{Bedford-Kim:2004}).
Writing $N=n_1+n_2+n_3$, we identify this linear
action with an element of the Coxeter group $W(E_N)$
acting on the Minkowski lattice of rank $N+1$
(see \cite{Nagata,McMullen:2007}).

\medskip
Constructing a linear automorphism $L$ such that
$f=L\circ\sigma$ realizes prescribed orbit data is,
in general, a challenging problem. The realization
conditions impose six polynomial equations whose
degrees grow rapidly with the orbit lengths.
By considering quadratic birational maps properly
fixing a cubic curve, Diller \cite{Diller:2011}
developed a method for realizing a large class of
orbit data using the group structure of the
invariant cubic.

More generally, McMullen \cite{McMullen:2007}
considered the problem of realizing prescribed
elements of $W(E_N)$ by rational surface
automorphisms, without restricting the degree of
the underlying birational maps. In particular,
he showed that an element of $W(E_N)$ with spectral
radius greater than one and no periodic roots can
be realized by an automorphism of a rational surface
obtained by blowing up points on a cubic curve.

\medskip
A particularly interesting feature of the constructions
of Diller and McMullen is the existence of real
realizations of prescribed elements of $W(E_N)$.
For a given real cubic curve $\mathcal{C}$ and an
element $w\in W(E_N)$ realizable by a birational map
properly fixing $\mathcal{C}$, we are particularly
interested in realizations for which all the blowup
points lie in $\rptwo$.

For the family of orbit data considered in this article,
with a prescribed real cuspidal cubic, there is a
unique real realization up to real linear conjugacy
for which the cusp is an attracting fixed point.
The resulting automorphism $F:X\to X$ preserves
the real locus $X(\mathbb{R})$.
Since all $N$ blowup points are real, the restriction
$F_\mathbb{R}|_X(\mathbb{R})$ on $X(\mathbb{R})$ is a diffeomorphism of a
closed nonorientable surface of genus $N+1$.

\medskip
Thus, associated with a real rational surface
automorphism, we have two different dynamical actions:
the linear action of $F$ on the Picard group of the
complex surface $X$ and the topological action of
$F_{\mathbb{R}}$ on the real surface $X(\mathbb{R})$.
While the former is described by an element of
the Coxeter group $W(E_N)$, understanding the latter
requires a different approach.
One of the main objectives of this article is to
establish a connection between these two actions.

\medskip
In this article, we consider a family $\mathcal{F}$
of automorphisms of complex rational surfaces arising
from quadratic birational maps.
Each automorphism $F:X\to X$ in $\mathcal{F}$
satisfies the following conditions:
\begin{enumerate}
\item $F$ is a lift of a quadratic birational map
$f=L\circ\sigma$ on $\cptwo$.
\item The orbit data of $f$ is given by
$((n_1,n_2,n_3);(1\,2\,3))$, with
\[
1\leq n_1\leq n_2\leq n_3,\qquad
n_1+n_2+n_3\geq 10.
\]
\item The map $f$ properly fixes a cuspidal cubic
$\mathcal{C}$, with the cusp as an attracting
fixed point.
\item The map $f$ preserves the real locus $\rptwo$,
and all points in the three exceptional orbits lie
in the smooth part of the real locus of $\mathcal{C}$.
\end{enumerate}

The condition $n_1+n_2+n_3\geq 10$ guarantees that
the topological entropy of the complex surface
automorphism $F$ is strictly positive.
Moreover, $F$ preserves the real locus $X(\mathbb{R})$,
and its restriction to $X(\mathbb{R})$ is a
diffeomorphism of a closed nonorientable surface
of genus $1+n_1+n_2+n_3$.

\medskip
By the realization results of Diller
\cite{Diller:2011,Diller-Kim}, the family $\mathcal{F}$,
up to real linear conjugacy of the underlying
birational maps, is parametrized by the set of
realizable orbit data
\[
\begin{aligned}
\Omega_2^*=\big\{&
((n_1,n_2,n_3);(1\,2\,3)):
1\leq n_1\leq n_2\leq n_3,\quad
n_1+n_2+n_3\geq 10,\\
& (n_1,n_2,n_3)\notin
\{(n,n,n),(1,n,n),(2,2,n):n\in\mathbb{N}\}
\big\}.
\end{aligned}
\]
For each $\omega=(\ob;(1\,2\,3))\in\Omega_2^*$,
we denote the corresponding real surface and
diffeomorphism by
\[
X_\ob:=X(\mathbb{R}),\qquad
F_\ob:=F|_{X(\mathbb{R})}.
\]

\medskip
To make use of the results in the author's previous
work \cite{Kim-Klassen,Kim-Park}, we work with the
inverse diffeomorphism
\[
h_\ob:=F_\ob^{-1},
\]
for which the cusp is a repelling fixed point.

\medskip
Let us fix $N=n_1+n_2+n_3\geq 10$ and denote by
$\mathcal{C}_{\mathbb{R}}$ the real locus of the
strict transform of the invariant cuspidal cubic.
The curve $\mathcal{C}_{\mathbb{R}}$ intersects each
real exceptional curve transversely at exactly one
point and passes through the original crosscap coming
from $\rptwo$ exactly once.
Consequently, by \cite[Proposition~3.5]
{Nicholls-Scherich-Shneidman:2023}, the complement
$X(\mathbb{R})\setminus\mathcal{C}_{\mathbb{R}}$
is an orientable surface of genus $\lfloor N/2\rfloor$
with one puncture if $N$ is even and two punctures
if $N$ is odd.

\medskip
Since $h_\ob$ preserves the invariant curve, it
restricts to a diffeomorphism of this complement.
By identifying these complements with a fixed
orientable surface $\Sigma_N$, we obtain a family
of homeomorphisms of $\Sigma_N$ parametrized by
the orbit data
\[
\Omega_2(N)=
\{\omega=(\ob;(1\,2\,3))\in\Omega_2^*:
n_1+n_2+n_3=N\}.
\]
We denote the homeomorphism corresponding to
$\omega\in\Omega_2(N)$ by $\hat h_\omega$ or,
since the permutation is fixed, simply by $\hat h_\ob$.

\medskip
To determine the mapping classes of these homeomorphisms,
we compute their induced actions on the fundamental
group and apply the Dehn--Nielsen--Baer theorem.
Working with the cut surface is particularly convenient
because, independently of the parity of $N$, its
fundamental group is a free group of rank $N$:
\[
\pi_1(\Sigma_N)\cong\mathbb{F}_N.
\]

\medskip
Since the classical work of Lickorish
\cite{Lickorish:1964} and Humphries
\cite{Humphries:1979}, Dehn twists have played a
fundamental role in the study of mapping class groups.
The problem of finding explicit Dehn twist
factorizations for prescribed mapping classes has
also been studied; see, for instance,
\cite{Dhanwani:2023}.
The relationship between products of Dehn twists
and Coxeter groups has been explored in various
settings, including the constructions of Coxeter
links and Coxeter mapping classes
\cite{Hironaka:2004,Leininger:2004,Hironaka-Liechti:2016}.
For a general treatment of mapping class groups,
we refer the reader to the book of Farb and Margalit
\cite{Farb-Margalit:2012}.

\medskip
In contrast to constructions in which mapping classes
are obtained from a prescribed configuration of
simple closed curves, our starting point is a family
of homeomorphisms arising from real rational surface
automorphisms. We show that, for each fixed $N$,
all the mapping classes in this family admit explicit
factorizations into Dehn twists along a single
collection $\mathcal{D}_N$ of $N$ simple closed curves
whose configuration graph is of type $E_N$.

\medskip
The homeomorphisms $\hat h_{(1,1,n)}$, $n\geq 8$,
are closely related to the work of Leininger
\cite{Leininger:2004}. He showed that the product of
two positive multi-twists associated with a filling
configuration of type $E_N$, $N\geq 10$, is
pseudo-Anosov, with stretch factor equal to the
spectral radius of the corresponding Coxeter element.
This product in \cite{Leininger:2004} of two positive multi-twists contains each generator once.
The products containing each generator once are conjugate by commutations and cyclic permutations because \(E_N\) is a tree.
In particular, when $N=10$, the stretch factor is
Lehmer's number.

\medskip
We show that the mapping class of $\hat h_{(1,1,n)}$
is conjugate to that of such a product of two
positive multi-twists.
Starting from this Coxeter case, we obtain
factorizations for the remaining orbit data
using individual Dehn twists along the curves in
the same configuration.

\medskip
The key observation in determining the induced action
on $\mathbb{F}_N$ is that the cyclic ordering of the
exceptional curves along the invariant cubic encodes
the free-group automorphism. By examining how this
cyclic ordering changes with the orbit data, we obtain
an inductive construction of Dehn twist factorizations
of the corresponding mapping classes.

Our first main result is the following.

\begin{mainthmA}
For each $N\geq 10$, there exists a collection
$\mathcal{D}_N$ of $N$ simple closed curves filling
$\Sigma_N$ whose configuration graph is of type $E_N$,
such that for every $\omega=(\ob;(1\,2\,3))\in\Omega_2(N)$,
we have
\[
[\hat h_\ob]=[T_\ob]\quad\text{in }\mcg(\Sigma_N),
\]
where
\[
T_\ob=T_{\eta_1}^{\epsilon_1}\cdots
T_{\eta_k}^{\epsilon_k},
\qquad
\eta_j\in\mathcal{D}_N,\quad
\epsilon_j\in\{1,-1\},
\]
and $T_\eta$ denotes the positive Dehn twist along $\eta$.
Explicit inductive formulas for $T_\ob$ are given in
Sections~\ref{S:mcf11n}--\ref{SSS:tokmm},
together with Lemma~\ref{L:gamma_fac}.

In particular, for every $\omega\in\Omega_2(N)$,
\[
[\hat h_\ob]\in G_N
=\langle T_\eta:\eta\in\mathcal{D}_N\rangle
\subseteq\mcg(\Sigma_N).
\]
\end{mainthmA}

Theorem A is proved in Section~\ref{S:MCF}
(see Theorem~\ref{T:MCF}).

\medskip
The appearance of the Coxeter graph of type $E_N$
in the above theorem is particularly interesting,
since the action of the corresponding complex rational
surface automorphism on the Picard lattice is also
represented by an element of $W(E_N)$.
This leads us to consider the Artin group $A(E_N)$
and the two natural epimorphisms
\[
W(E_N)
\overset{\pi_W}{\twoheadleftarrow}
A(E_N)
\overset{\pi_T}{\twoheadrightarrow}
G_N.
\]
Neither of these epimorphisms is injective
(see \cite{Wajnryb:1999} for the noninjectivity of
$\pi_T$).
Nevertheless, the explicit Dehn twist factorizations
in Theorem A allow us to single out a particular
Artin lift $B_\ob$ of the mapping class of $\hat h_\ob$.
Let $H_\ob$ denote the corresponding complex rational
surface automorphism whose restriction to the real
locus is $h_\ob$.

\medskip
Remarkably, under the canonical projection $\pi_W$,
the Artin lift $B_\ob$ recovers, up to conjugacy,
the element of $W(E_N)$ representing the induced
action of $H_\ob$ on the Picard lattice.
We do not claim that this compatibility holds for
arbitrary Artin lifts. Rather, it reveals a remarkable
coherence in our construction:
\begin{itemize}
\item The orbit data determine the cyclic ordering
of the exceptional curves.
\item The cyclic ordering encodes the free-group
automorphism.
\item Changes in that ordering guide the inductive
Dehn twist factorizations.
\item The Coxeter projections of the resulting
Artin lifts recover the original orbit data through
the cyclic distances between three distinguished
indices in a permutation.
\end{itemize}

\begin{figure}[ht]
   \centering
   \includegraphics[width=.78\linewidth]{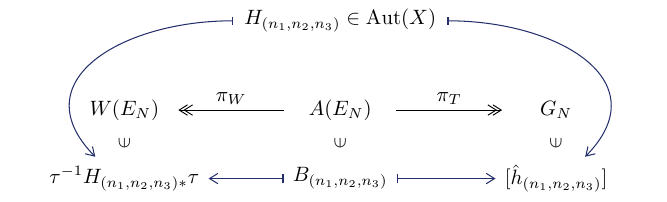}
   \caption{The Artin lift $B_{(n_1,n_2,n_3)}$ and its two projections.
   The permutation $\tau$ relabels the exceptional classes as in Theorem~B.}
   \label{F:artin-lift}
 \end{figure}

Our second main result is the following.

\begin{mainthmB}
For each $\omega=(\ob;(1\,2\,3))\in\Omega_2^*$
with $N=n_1+n_2+n_3$, the Artin lift
$B_\ob\in A(E_N)$ obtained from our explicit
Dehn twist factorization satisfies the following
properties:
\begin{enumerate}
\item $\pi_T(B_\ob)=[\hat h_\ob]$
in $\mcg(\Sigma_N)$;
\item With respect to a suitable geometric basis of
$\pic(X)$, there exists a permutation $\tau\in S_N$
such that
\[
\tau\pi_W(B_\ob)\tau^{-1}=H_{\ob *}.
\]
\end{enumerate}
\end{mainthmB}

Theorem B is established in Theorem~\ref{T:ArtinLift}.

\medskip
The article is organized as follows.
In Section~2, we introduce the family of quadratic
rational surface automorphisms and the induced
homeomorphisms of the orientable surfaces $\Sigma_N$.
In Section~3, we describe the method of computing
the induced outer automorphisms of $\mathbb{F}_N$
using reading curves and list the cyclic orderings
of the crosscaps along the invariant cubic.
In Section~4, we construct the collection
$\mathcal{D}_N$ of simple closed curves of type $E_N$
and compute the induced actions of the associated
Dehn twists on $\mathbb{F}_N$.
In Section~5, we establish the mapping class
factorizations and prove Theorem~A.
In Section~6, we construct the corresponding Artin lifts
and prove Theorem~B.
Finally, in the appendix, we give explicit representatives
of the induced outer automorphisms of $\mathbb{F}_N$
for each orbit datum in $\Omega_2^*$.

\section{Real Rational Surface Automorphisms}\label{S:rat}
Let us consider a quadratic birational map $f$ of $\cptwo$ of the form
\[ f = L \circ \sigma, \]
where $L \in \aut(\cptwo)$ and $\sigma$ is the standard Cremona
involution
\[ \sigma(x_1:x_2:x_3) = (x_2x_3:x_1x_3:x_1x_2). \]
The exceptional locus of $f$ consists of the three coordinate lines
\[ \mathcal{E}(f) = M_1 \cup M_2 \cup M_3, \]
where
\[ M_i := \{x_i=0\}, \quad i=1,2,3. \]
The indeterminacy locus of $f$ consists of the pairwise intersections
of the irreducible components of the exceptional locus:
\[ \mathcal{I}(f) = \{e_1=(1:0:0),\ e_2=(0:1:0),\ e_3=(0:0:1)\}. \]

The inverse map $f^{-1} = \sigma \circ L^{-1}$ has exceptional locus
\[ \mathcal{E}(f^{-1}) = L_1 \cup L_2 \cup L_3, \]
where
\[ L_i := L(M_i), \quad i=1,2,3. \]
Its indeterminacy locus is given by
\[ \mathcal{I}(f^{-1}) = \{p_1,p_2,p_3\}, \]
where $p_i := L(e_i)$ for $i=1,2,3$.

\medskip

Note that $f$ contracts $M_i$ to $p_i$, while $f^{-1}$ contracts
$L_i$ to $e_i$:
\[ f (M_i \setminus \mathcal{I}(f)) = \{ p_i \} \subset \mathcal{I}(f^{-1}), \qquad f^{-1} (L_i \setminus \mathcal{I}(f^{-1}) ) = \{e_i\} \subset \mathcal{I}(f).\]

\subsection{Orbit Data of a quadratic birational map}\label{SS:orbitdata}
For each \(i=1,2,3\), let
\[ n_i = \inf \{ n\geq 1 : f^n M_i \in \mathcal{I}(f)\} \in \mathbb{N} \cup \{\infty\}.\]
Here, $f^j M_i$ denotes the point $f^{j-1} (p_i)$ whenever the latter is defined. Thus, \(f^j M_i\) is a proper point in \(\cptwo\) for every positive integer \(  j \le n_i\).
We call the set  \[ \mathcal{O}_i \ :=\ \{ f^j M_i : j=1, \dots, n_i\}\] the orbit of $M_i$.

\medskip

Suppose all three orbits are finite and that there exists a permutation \(\rho \in S_3\) such that \[ f^{n_i} M_i = e_{\rho(i)}, i = 1,2,3.\] 
Then the three orbits are pairwise disjoint, and \( f\) lifts to an automorphism of a rational surface obtained by blowing up all the points in $\mathcal{O}_1 \cup \mathcal{O}_2 \cup \mathcal{O}_3$. Furthermore, the induced linear action of the automorphism on the N\'{e}ron-Severi group, with respect to the natural basis associated with the blowups, is completely determined by the three positive integers $n_1,n_2, n_3$ and the permutation $\rho$.

We call the data consisting of these positive integers and a permutation the \emph{orbit data of \(f\)} and denote it by 
\[ \mathcal{O}(f) = ((n_1, n_2, n_3); \rho). \]

\medskip
The notion of orbit data can be extended to birational maps of arbitrary degree $d\ge 2$. In general, however, the orbits of exceptional curves need not be pairwise disjoint. For more general treatments of orbit data, see \cite{Bedford-Kim:2004, Diller:2011, Uehara:2010, Kim:2023}.

\subsection{Realization of Orbit Data}\label{SS:realization}

We now consider the set of all possible orbit data
 \[  \{  ((n_1, n_2, n_3); \rho) : n_i \in \mathbb{N}, \rho \in S_3\}.\] 
For $\omega=((n_1, n_2, n_3); \rho)$, we say that a quadratic birational map $f$ realizes $\omega$ if $\mathcal{O}(f) = \omega$.

\medskip
Realizing prescribed orbit data is in general a challenging problem. One approach is to consider birational maps preserving a cubic curve. We say that $f$ properly fixes a cubic curve $\mathcal{C}$ if  
\[\overline{f(\mathcal{C} \setminus \mathcal{I}(f) ) } \ = \ \mathcal{C},\]
and 
\[ \mathcal{I}(f) \cup \mathcal{I}(f^{-1}) \subset \mathcal{C}_{\mathrm{reg}}.\]
A quadratic birational map properly fixing a given cubic
curve is uniquely determined by its indeterminacy points
and its restriction to the curve.
Diller \cite{Diller:2011} studied the realization of orbit
data by quadratic birational maps properly fixing cubic
curves, with particular emphasis on those giving rise
to automorphisms of positive entropy.
For more general realization results, see
\cite{McMullen:2007, Uehara:2010, Kim:2023}.

\medskip
In this article, we focus on quadratic birational maps
properly fixing a cuspidal cubic and realizing orbit data
in the set
\[
\Omega_2 = \{ ((n_1,n_2,n_3);(1\,2\,3)): n_1+n_2+n_3 \ge 10, \ \ 1\le  n_1\leq n_2\leq n_3 <\infty  \}. 
\]
We emphasize that this restriction does not cover all orbit data with a cyclic permutation. This family of birational maps and their lifts to
automorphisms has been studied in
\cite{Bedford-Kim:2009,Diller:2011, Diller-Kim, Kim-Klassen, Kim-Park}.
We briefly recall the relevant constructions and results
needed to describe the induced action on the fundamental
group. 

\medskip 
Suppose that a quadratic birational map $f$ realizes orbit data $\omega \in \Omega_2$. By formulas in \cite{Bedford-Kim:2004}, we see that the dynamical degree is the largest real root of the polynomial
\[ \chi_{(n_1, n_2,n_3)} (t) =  (t-1) \left ( (t^{n_1}+1) (t^{n_2}+1) (t^{n_3}+1)+1\right) -  t^{n_1+n_2+n_3} +1.\]
For $\omega \in \Omega_2$, the largest real root, denoted by $\lambda$, satisfies $1< \lambda <2$ and is strictly increasing in each of the orbit lengths $n_1, n_2,n_3$. 
By \cite{Nagata,Diller-Favre:2001}, $\lambda$ is either
a Salem number or a reciprocal quadratic integer.
Since $\lambda\in(1,2)$ for $\omega\in\Omega_2$,
it must be a Salem number.

The condition $n_1+n_2+ n_3\ge 10$ ensures that the dynamical degree of any realization of $\omega$ is strictly greater than $1$, or equivalently, that its lift to an automorphism of a complex rational surface has positive topological entropy.

\medskip
The following theorem is a reformulation of the
realization results in \cite[Theorem 3.5]{Diller:2011}
and \cite[Table 1]{Diller-Kim}, adapted to our setting.
\begin{thm}\cite{Diller:2011, Diller-Kim}
Suppose $\omega =((n_1, n_2,n_3); (1\,2\,3))\in \Omega_2$.
There exists a quadratic birational map $f=L\circ \sigma$, with $L \in \aut(\cptwo)$, properly fixing a cuspidal cubic and satisfying
 \begin{enumerate}
\item $f$ realizes $\omega$;
\item $f$ preserves the real locus of $\cptwo$;
\item the cusp is an attracting fixed point of $f$;
\end{enumerate} if and only if \[(n_1, n_2, n_3) \not\in\{ (1,n,n), (2,2,n),(n,n,n): n\in \mathbb{N}\}.\]
Furthermore, such a realization is unique up to real linear conjugacy.
\end{thm}

By the above theorem, the set of realizable orbit data
in $\Omega_2$ is given by
\[
\Omega_2^* =
\{ \omega=((n_1,n_2,n_3);(1\,2\,3))\in\Omega_2 :
(n_1,n_2,n_3)\notin
\{(1,n,n),(2,2,n),(n,n,n):n\in\mathbb{N}\}\}.
\]

\medskip
Suppose $\omega=((n_1,n_2,n_3);(1\,2\,3))\in\Omega_2^*$, and let $f$ be a realization as in the
above theorem. Then $f$ lifts to an automorphism $F$
of the rational surface $X$ obtained by blowing up
all the points in
$\mathcal{O}_1\cup\mathcal{O}_2\cup\mathcal{O}_3$.
Since $f$ preserves the real locus of $\cptwo$ and
the points $e_1,e_2,e_3$ are real, all
the points in the three exceptional orbits lie on
the real locus of the invariant cuspidal cubic.
Consequently, $F$ preserves the real locus $X(\mathbb{R})$ ,
and its restriction to $X(\mathbb{R})$ is a diffeomorphism.

\medskip
We denote this real surface and its diffeomorphism by
\[
X_{(n_1,n_2,n_3)} := X(\mathbb{R}), \qquad
F_{(n_1,n_2,n_3)} := F|_{X(\mathbb{R})}.
\]
We denote the corresponding quadratic birational map on $\cptwo$ by $f_\ob$. Since $\rho= (1\,2\,3)$, the orbits of the exceptional lines are given by
 \[ \mathcal{O}_i = \{ f_\ob^j M_i  : 1 \leq j \leq n_i \},\]
 with 
 \[ f_\ob M_i = p_i, \qquad f^{n_i}_\ob M_i = e_{i+1},\]
 where the indices of the indeterminacy points are taken modulo $3$.  

\medskip
Topologically, $X_{(n_1,n_2,n_3)}$ is a closed nonorientable surface of genus $1+n_1+n_2+n_3$.
We denote by $C_{(n_1,n_2,n_3)}$ the real locus of the strict transform of the invariant cuspidal cubic.
Each blowup introduces a crosscap whose core circle
is the corresponding real exceptional curve.
Since all the blowup points are smooth points of the
invariant cubic, $C_{(n_1,n_2,n_3)}$ intersects each
of these core circles transversely at exactly one point.
The core circle of the original crosscap coming from
$\rptwo$ can also be chosen to have this property.
Thus $C_{(n_1,n_2,n_3)}$ passes through each of the
$1+n_1+n_2+n_3$ crosscaps exactly once.

\subsubsection{Cyclic order of crosscaps}
The invariant cuspidal cubic $C_{(n_1,n_2,n_3)}$ admits
a parametrization
\[
C_{(n_1,n_2,n_3)}
= \{\gamma(t):t\in\mathbb{R}\cup\{\infty\}\}.
\]
The cyclic order in which the cubic meets the core circles
of the crosscaps introduced by the blowups is determined by
the order of the points in the three exceptional orbits.
This order can be computed using the parametrization given
by Diller \cite{Diller:2011} and can be recovered from
Table~1 in the Appendix of \cite{Diller-Kim}.
Note that the points denoted by $p_i^+$ in
\cite{Diller-Kim} correspond to $e_i$ in our notation.

\subsection{Real rational surface automorphisms with a repelling fixed point}\label{SS:inverse}

The growth rate of the induced action on the fundamental
group for this family of real rational surface automorphisms
has been studied by Kim and Klassen \cite{Kim-Klassen}
and Kim and Park \cite{Kim-Park}.
For the computation of the induced action, it is convenient
to work with automorphisms for which the cusp is a repelling
fixed point. Accordingly, most of the results in
\cite{Kim-Klassen, Kim-Park} concern the inverse maps.
To make use of their results, we adopt the same convention.

Let
\[
h_\ob := F_\ob^{-1}.
\]
Then $h_\ob$ is a real rational surface automorphism of
$X_\ob$ preserving $C_\ob$, with the cusp of $C_\ob$
as a repelling fixed point.

\medskip
For each point $q\in\mathcal{O}_1\cup\mathcal{O}_2
\cup\mathcal{O}_3$, we denote by $\mathcal{E}(q)$ the
corresponding real exceptional curve in $X_\ob$,
which is the core circle of a crosscap.
We label the exceptional curves over the points in
$\mathcal{O}_3$ by
\[
a_i := \mathcal{E}(f_\ob^{n_3+1-i}M_3),
\qquad i=1,\dots,n_3.
\]
In particular,
\[
a_1 = \mathcal{E}(f_\ob^{n_3}M_3) = \mathcal{E}(e_1),
\qquad
a_{n_3} = \mathcal{E}(f_\ob M_3) = \mathcal{E}(p_3).
\]
It follows that
\[
h_\ob:\quad L_1 \mapsto a_1 \mapsto a_2
\mapsto \cdots \mapsto a_{n_3} \mapsto M_3,
\]
where, by abuse of notation, $L_1$ and $M_3$ denote
the real loci of their respective strict transforms
under the blowup.

\medskip
Similarly, we label the exceptional curves over the
points in $\mathcal{O}_1$ and $\mathcal{O}_2$ by
\[
\begin{aligned}
&b_i := \mathcal{E}(f_\ob^{n_1+1-i}M_1),
\qquad i=1,\dots,n_1,\\
&c_i := \mathcal{E}(f_\ob^{n_2+1-i}M_2),
\qquad i=1,\dots,n_2.
\end{aligned}
\]
It follows that
\[
h_\ob:\quad
\left\{
\begin{aligned}
&L_2 \mapsto b_1 \mapsto b_2
\mapsto \cdots \mapsto b_{n_1} \mapsto M_1,\\
&L_3 \mapsto c_1 \mapsto c_2
\mapsto \cdots \mapsto c_{n_2} \mapsto M_2.
\end{aligned}
\right.
\]

\medskip
To simplify the notation, we use the same labels
$a_i,b_i,c_i$ to denote the real exceptional curves
(or equivalently, the core circles of the crosscaps),
the corresponding crosscaps, and the associated
blow-up points, depending on the context.

\subsection{Diffeomorphisms on orientable surfaces}\label{SS:diffeo}

For each $\omega\in\Omega_2^*$, let
$N=n_1+n_2+n_3$.
Recall that the real rational surface $X_\ob$ is a
closed nonorientable surface of genus $1+N$ with
Euler characteristic $1-N$.
Since the invariant curve $C_\ob$ passes through each
crosscap, including the original crosscap coming
from $\rptwo$, exactly once, we have the following lemma.

\begin{lem}
The invariant curve $C_\ob$ is nonseparating.
Furthermore, it is one-sided if $N$ is even and
two-sided if $N$ is odd.
\end{lem}

\begin{proof}
Since $C_\ob$ intersects the core circle of each
crosscap transversely at exactly one point, it is
nonseparating. Its sidedness is determined by the
parity of the number $1+N$ of crosscaps through
which it passes.
\end{proof}

We now recall a result of Nicholls, Scherich, and
Shneidman concerning the orientability of a surface
obtained by cutting along a simple closed curve.

\begin{prop}\cite[Proposition~3.5]
{Nicholls-Scherich-Shneidman:2023}
Let $X$ be a closed nonorientable surface of genus $g$,
and let $c$ be a simple closed curve in $X$ passing
through each of its $g$ crosscaps exactly once.
Then cutting $X$ along $c$ produces an orientable surface.
\end{prop}

We denote the complement of the invariant curve
$C_\ob$ by
\[
\hat X_\ob := X_\ob\setminus C_\ob,
\]
and refer to it as the cut surface.
By the above lemma and proposition, $\hat X_\ob$ is
a connected orientable surface with one puncture if
$N$ is even and two punctures if $N$ is odd.

\medskip
Let $S_{g,n}$ denote an orientable surface of
genus $g$ with $0$ boundary components and $n$ punctures.
Since $\chi(\hat X_\ob)=\chi(X_\ob)=1-N$, we obtain
\[
\hat X_\ob\cong
\begin{cases}
S_{N/2,1}, & \text{if } N\equiv 0\pmod{2},\\
S_{(N-1)/2,2}, & \text{if } N\equiv 1\pmod{2}.
\end{cases}
\]

In either case, the fundamental group of $\hat X_\ob$
is a free group of rank $N$:
\[
\pi_1(\hat X_\ob) \cong \mathbb{F}_N.
\]
Since $h_\ob$ preserves the invariant curve $C_\ob$,
it restricts to a diffeomorphism
\[
\hat h_\ob := h_\ob|_{\hat X_\ob}
: \hat X_\ob \longrightarrow \hat X_\ob.
\]

For the study of the mapping class of $\hat h_\ob$,
we fill in the punctures with marked points.
Thus, by extending $\hat h_\ob$ to the resulting
closed surface, we may regard its mapping class as
that of a closed orientable surface of genus $N/2$
with one marked point if $N$ is even, and of genus
$(N-1)/2$ with two marked points if $N$ is odd.

\subsection{Homeomorphisms on an orientable surface}\label{SS:homeo}

Fix $N\geq 10$ and let $Y_N$ be a closed nonorientable
surface of genus $N+1$ with a distinguished simple
closed curve $C_N$ passing through every crosscap
exactly once. Let
\[
\Sigma_N := Y_N\setminus C_N.
\]
Then we have 
\[
\Sigma_N \cong
\begin{cases}
S_{N/2,1}, & \text{if } N\equiv 0\pmod{2},\\
S_{(N-1)/2,2}, & \text{if } N\equiv 1\pmod{2}.
\end{cases}
\]

\medskip
For each $\omega\in\Omega_2^*$ with $n_1+n_2+n_3=N$,
we choose a homeomorphism of pairs
\[
\Phi_\omega:(X_\ob,C_\ob)\longrightarrow(Y_N,C_N).
\]
Such a homeomorphism can be constructed by first
identifying $C_\ob$ with $C_N$, respecting the cyclic
order of the crosscaps, and extending this identification
to the surfaces.

\medskip
Let $\phi_\omega$ denote the restriction of
$\Phi_\omega$ to $\hat X_\ob$. Via this identification,
we regard $\hat h_\ob$ as a homeomorphism
\[
\psi_\ob :=
\phi_\omega\circ\hat h_\ob\circ\phi_\omega^{-1}
:\Sigma_N\longrightarrow\Sigma_N.
\]
Thus, for a fixed $N$, all orbit data under consideration
give rise to homeomorphisms of the same orientable
surface $\Sigma_N$.

\medskip
For each $N\geq 10$, let
\[
\Omega_2(N) =
\{ \omega=((n_1,n_2,n_3);(1\,2\,3))\in\Omega_2^* :
n_1+n_2+n_3=N\}.
\]
Thus $\Omega_2(N)$ indexes the family of homeomorphisms
on the orientable surface $\Sigma_N$.

\section{Action on the fundamental group}\label{S:fun}
Kim and Klassen \cite{Kim-Klassen} showed how to determine the induced action $h_{\ob *}$ on the fundamental group $\pi_1(X_\ob)$ from the orbits of the exceptional lines. Subsequently, Kim and Park \cite{Kim-Park} computed the induced action $\hat h_{\ob *}$ on the fundamental group $\pi_1(\hat X_\ob)$ for the case $n_1=1$. The key ingredient in these computations is a collection of \emph{reading curves} dual to a chosen set of generators of the fundamental group.

\medskip
To make our exposition self-contained, we briefly describe the reading-curve method and illustrate its use in the case $n_1=n_2=1$. The remaining cases can be handled in the same way once the cyclic order of the crosscaps along $C_\ob$ is determined. For the convenience of the reader, we provide a complete list of the cyclic orderings of the crosscaps at the end of this section and give the corresponding induced actions on the fundamental group in the Appendix.

\subsection{Reading curves}\label{SS:readingc}

The idea of reading curves is to recover the homotopy class of a based loop from its successive intersections with a collection of curves dual to a chosen set of generators of the fundamental group. Each crossing of a reading curve contributes the corresponding generator or its inverse, depending on the direction of the crossing.
See \cite{Coh, Kim-Klassen} for more details.

\begin{figure}[h]
\includegraphics[height=1in]{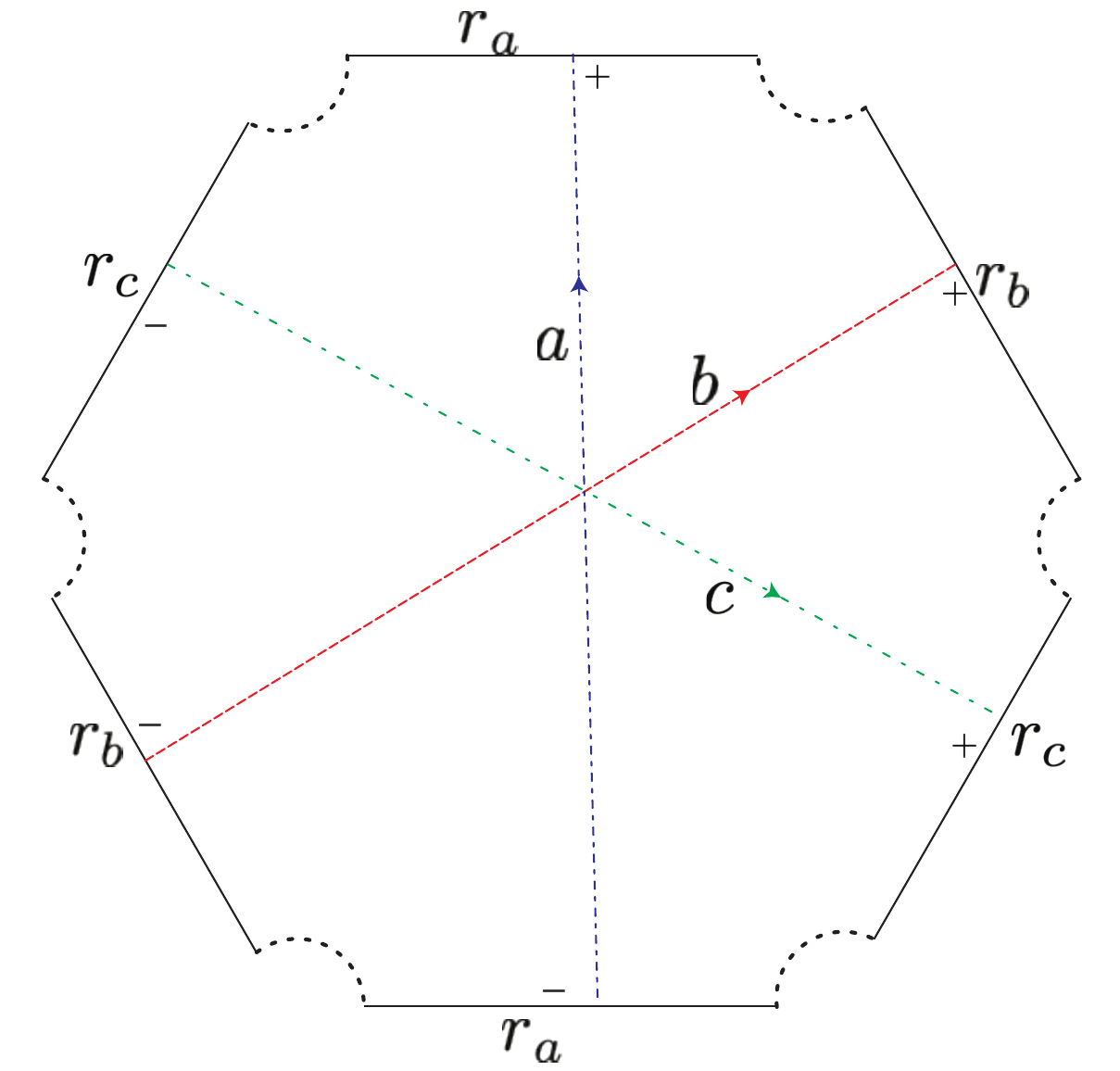}
\caption{The reading curves $r_a,r_b,r_c$ and the corresponding generators $a,b,c$ of $\pi_1(\hat X)$.}
\label{F:cutX}
\end{figure}

\medskip
We illustrate this method using a cut surface obtained from a nonorientable surface. Let
\[
X=\rptwo\#\rptwo\#\rptwo\#\rptwo
\]
and let $\delta$ be a simple closed curve that passes through each crosscap exactly once. Then
$\hat X=X\setminus\delta$ is an orientable surface of genus one with two punctures, and
\[
\pi_1(\hat X)\cong\mathbb{F}_3.
\]
Figure~\ref{F:cutX} depicts $\hat X$ as a hexagon with opposite sides identified, where the dotted arcs near
the corners indicate the cut along $\delta$.

We choose the three generators $a,b,c$ and the basepoint $*$ as shown in Figure~\ref{F:cutX}.
The reading curves $r_a,r_b,r_c$ are dual to these generators and are represented by the sides of the hexagon. Cutting along the reading curves produces a simply connected fundamental polygon.

The $\pm$ signs next to the sides indicate the signs of the corresponding generators. For instance, we orient the generator $a$ upward, so that an oriented curve entering the top side contributes $a$, while entering the bottom side contributes $a^{-1}$. The generators $b$ and $c$ are treated similarly.

\medskip
The homotopy class of a based loop is thus obtained by recording, in order, its successive crossings of the reading curves with their corresponding signs. For an unbased oriented closed curve, this determines its conjugacy class in the fundamental group.

\begin{figure}[h]
\includegraphics[height=1.3in]{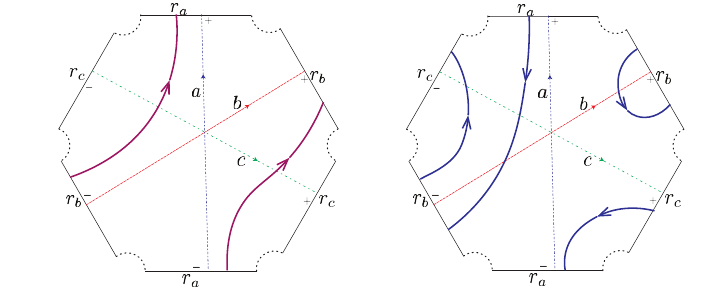}
\caption{The word associated with the red curve on the
left is $ab$, while that associated with the blue curve
on the right is $c^{-1}a^{-1}b^{-1}b=c^{-1}a^{-1}$.}
\label{F:cutXreading}
\end{figure}

Figure~\ref{F:cutXreading} illustrates two examples of this procedure. The same method applies to cut surfaces of arbitrary genus arising from the real rational surface automorphisms considered in this article.

\subsection{The case $n_1=n_2=1$}\label{SS:coxeter}

\begin{figure}
\includegraphics[height=1.2in]{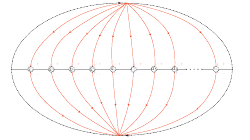}
\caption{The set of generators and the reading curves on $\hat X_{(1,1,n_3)}$}
\label{F:gen}
\end{figure}

We illustrate our choice of generators and reading curves for the case $n_1=n_2=1$ in Figure~\ref{F:gen}. In this figure, the horizontal curve passing through all
the crosscaps is removed, and antipodal points on the outer boundary circle are identified.

\medskip
We choose the vertical curves passing through the exceptional curves as generators and the horizontal curves inside the crosscaps as reading curves.
A crossing from top to bottom contributes the corresponding generator, while a crossing from bottom to top contributes its inverse.

We choose a basepoint $p$ and a path $\gamma_*$ from $q:=\hat h_\ob(p)$ to $p$ that is disjoint from all reading curves. Thus the basepoint-changing path $\gamma_*$ contributes no letters when reading the images of the generators.

\begin{figure}
\includegraphics[height=1.2in]{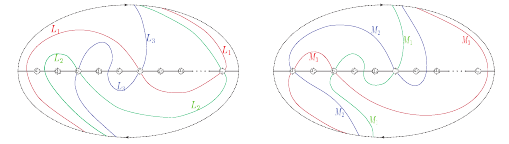}
\caption{LHS: $\hat X_{(1,1,n_3)}$ with $L_1, L_2, L_3$, RHS:  $\hat X_{(1,1,n_3)}$ with $M_i$ }
\label{F:exceptional}
\end{figure}

\medskip
Recall from Section~2 that
\[
h_{(1,1,n_3)}:\quad
\left\{
\begin{aligned}
&L_1\mapsto a_1\mapsto\cdots\mapsto a_{n_3}\mapsto M_3,\\
&L_2\mapsto b_1\mapsto M_1,\\
&L_3\mapsto c_1\mapsto M_2.
\end{aligned}
\right.
\]
Consequently, the successive intersections of a curve with the exceptional curves and the lines $L_i$ determine the successive intersections of its image with the exceptional curves and the lines $M_i$. Using the lines $M_i$ as barriers, we determine the directions in which the image crosses the reading curves.
The strict transforms of $L_i$ and $M_i$ are depicted in Figure~\ref{F:exceptional}.

We illustrate this procedure by computing the images of two generators, $a_1$ and $c_1$.

\subsubsection{Image of the generator $a_1$}

\begin{figure}
\includegraphics[height=1.2in]{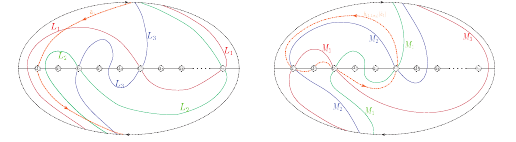}
\caption{LHS: $\tilde a_1$ with $L_1,L_2,L_3$; RHS:  $h_{(1,1,n_3)}(\tilde a_1)$ with $M_1, M_2, M_3$ }
\label{F:a1}
\end{figure}

Let $\tilde a_1$ be the curve representing the generator $a_1$. As shown in Figure~\ref{F:a1}, the curve $\tilde a_1$ intersects
\[
L_1\ \to\ a_1\ \to\ L_2\ \to\ L_3
\]
in this order. Consequently, its image under $h_{(1,1,n_3)}$ intersects
\[
a_1\ \to\ a_2\ \to\ b_1\ \to\ c_1
\]
in the same order. Since the image is disjoint from all three lines $M_i$, it must cross $a_1$ and $b_1$ from top to bottom and $a_2$ and $c_1$ from bottom to top, as shown in Figure~\ref{F:a1}. Thus
\[
\hat h_{(1,1,n_3)*}(a_1)
= a_1a_2^{-1}b_1c_1^{-1}.
\]

\subsubsection{Image of the generator $c_1$}

\begin{figure}
\includegraphics[height=1.2in]{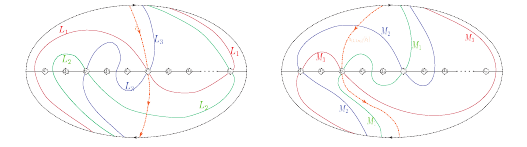}
\caption{LHS: $\tilde c_1$ with $L_1,L_2,L_3$; RHS:  $h_{(1,1,n_3)}(\tilde c_1)$ with $M_1, M_2, M_3$ }
\label{F:c1}
\end{figure}

Similarly, let $\tilde c_1$ be the curve representing the generator $c_1$. The successive intersections of $\tilde c_1$ and its image are given by
\[
\tilde c_1 : \quad c_1\ \to\ L_2\qquad \text{and} \qquad 
h_{(1,1,n_3)}(\tilde c_1):\quad M_2\ \to\ b_1.
\]
Since the image is disjoint from $M_1$ and $M_3$, it must cross $b_1$ from top to bottom, as shown in Figure~\ref{F:c1}. Hence
\[
\hat h_{(1,1,n_3)*}(c_1)=b_1.
\]

\medskip
Applying the same procedure to the remaining generators, we obtain the following proposition.

\begin{prop}\label{P:faction}The induced action $\hat h_{(1,1,n_3)*}$ on $\pi_1(\hat X_{(1,1,n_3)})$ is defined as follows: 
\begin{equation}\label{E:factionP} \hat h_{(1,1,n_3)*}\ \ :\ \  \left\{\ \  \begin{aligned} & a_1 \mapsto a_1 a_2^{-1} b_1 c_1^{-1} \\
& a_2 \mapsto a_1 b_1^{-1} a_3 c_1^{-1}\\
& a_3 \mapsto a_1 c_1 a_4^{-1}b_1 \\
& a_4 \mapsto a_1 a_5 c_1^{-1} b_1\\
& a_i \mapsto c_1 a_{i+1}^{-1}a_1^{-1} b_1\quad i=5, 6, \dots, n_3-1\\
&a_{n_3} \mapsto c_1\\
&b_1 \mapsto a_1\\
&c_1 \mapsto b_1.\\
\end{aligned}\right.\end{equation}
\end{prop}

\subsection{Automorphisms of a free group}\label{SS:funaction}

Recall that we choose a free basis of $\pi_1(\hat X_\ob)$
consisting of the homotopy classes of based loops,
each of which intersects the corresponding real
exceptional curve transversely at exactly one point
and is disjoint from all the other real exceptional
curves. By a further abuse of notation, we denote
these generators by $a_i,b_i,c_i$.

We now identify the fundamental groups of all cut surfaces
associated with orbit data in $\Omega_2(N)$ with the same
free group
\[
\mathbb{F}_N = \langle \alpha_1,\dots,\alpha_N\rangle.
\]
Using the cyclic order induced by the fixed
parametrization of $C_\ob$, we relabel the generators
as $\alpha_1,\dots,\alpha_N$, starting with
$\alpha_1=a_1$.

\medskip
With this identification, for a fixed $N$ and for all
$\omega=(\ob;(1\,2\,3))\in\Omega_2(N)$ , the induced
actions $\hat h_{\ob *}$ determine elements
of the same outer automorphism group:
\[
[\hat h_{\ob *}]\in\operatorname{Out}(\mathbb{F}_N),
\qquad N=n_1+n_2+n_3.
\]
In Appendix~\ref{S:action}, we give explicit formulas
for these automorphisms in terms of the generators
$\alpha_1,\dots,\alpha_N$ of $\mathbb{F}_N$.

\medskip

\medskip
Recall the reference surface $\Sigma_N$ introduced in
Section~\ref{SS:homeo}. We label the $N$ crosscaps
corresponding to the exceptional curves in cyclic order
and use the same convention for the generators to identify
\[
\pi_1(\Sigma_N)\cong
\mathbb{F}_N=\langle\alpha_1,\dots,\alpha_N\rangle.
\]
We choose the homeomorphism $\phi_\omega$ to respect
the labeling and orientations of the generators.
With these identifications, we have
\[
[\psi_{\ob *}]=[\hat h_{\ob *}]
\quad\text{in }\operatorname{Out}(\mathbb{F}_N).
\]

\subsection{Cyclic order of the crosscaps}\label{SS:cyclicorder}

For each $\omega\in\Omega_2^*$, the first and last
exceptional curves in the three orbits,
\[
a_1,\ b_1,\ c_1,\qquad
a_{n_3},\ b_{n_1},\ c_{n_2},
\]
play distinguished roles in the action of $h_\ob$. Depending on the orbit lengths, the cyclic order of the exceptional curves along $C_\ob$ takes one of six forms, which can be deduced from \cite[Table~1]{Diller-Kim}.

\medskip
Fix $N=n_1+n_2+n_3\geq 10$. In what follows, we list the cyclic order of the exceptional crosscaps starting with $a_1$, which we identify with $\alpha_1$ in $\mathbb{F}_N$.

\medskip
\noindent \textbf{Case 1: }$n_1=n_2=1, n_3 = N-2$
\[ a_1 - a_2 - b_1 - a_3 - a_4 - c_1 - a_5 - a_6 - a_7 -  \cdots - a_{N-2} \]

\noindent \textbf{Case 2: }$n_1=1, n_2=2, n_3 = N-3$
\[ a_1 - a_2 - b_1 - a_3  - c_1-a_4- c_2 - a_5  - a_6 -  \cdots - a_{N-3} \]

\noindent \textbf{Case 3: }$n_1=1, 3\le n_2<n_3-1$ 
\[ a_1 - a_2 - b_1 - c_1 - a_3 - c_2-  a_4 - \cdots-  c_{n_2} - a_{n_2+2}  -\cdots - a_{n_3} \]

\noindent \textbf{Case 4: }$n_1=1, n_2=n_3 -1$  
\[ a_1 - a_2 - c_1 - b_1 - a_3 - c_2-  a_4 - c_3 - a_5 - c_4  -  \cdots - a_{n_3} - c_{n_3-1} \]

\medskip
For the following two cases, we use the block notation
\[
\mathrm{ABC}_i := a_i-b_i-c_i, \qquad
\mathrm{ACB}_i := a_i-c_i-b_i, \qquad
\mathrm{AC}_i := a_i-c_i.
\]
A sequence of blocks with an empty index range is omitted.

\noindent
\textbf{Case 5: } $2\leq n_1\leq n_2<n_3$
\[
\mathrm{ABC}_1-\cdots-\mathrm{ABC}_{n_1}
-\mathrm{AC}_{n_1+1}-\cdots-\mathrm{AC}_{n_2}
-a_{n_2+1}-\cdots-a_{n_3}
\]

\noindent
\textbf{Case 6: } $2\leq n_1<n_2=n_3$
\[
\mathrm{ACB}_1-\cdots-\mathrm{ACB}_{n_1}
-\mathrm{AC}_{n_1+1}-\cdots-\mathrm{AC}_{n_2}
\]

In each of the above cases, the identification of the
generators $a_i,b_i,c_i$ with the ordered generators
$\alpha_1,\dots,\alpha_N$ is determined by their
positions in the displayed cyclic order.

\section{Dehn twists of type $E_N$ }\label{S:twists}
Throughout this section, we fix $N\geq 10$ and work on the cut surface
\[
\Sigma_N\cong S_{\lfloor N/2\rfloor,n},
\qquad
n=
\begin{cases}
1 & \text{if $N$ is even},\\
2 & \text{if $N$ is odd}.
\end{cases}
\]

\subsection{The set of simple closed curves}

We introduce a collection of simple closed curves on $\Sigma_N$ using the crosscap model described in the previous sections.

\begin{figure}[h]
\includegraphics[height=1.5in]{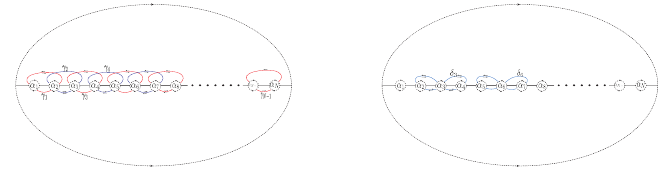}
\caption{Left: The curves $\gamma_i$, $i=1,\dots,N-1$.
Right: The curves $\delta_3$ and $\delta_6$.}
\label{F:gamma-delta}
\end{figure}

\medskip
For each $i=1,\dots,N-1$, let $\gamma_i\subset\Sigma_N$ be the simple closed curve passing through the two consecutive crosscaps $\alpha_i$ and $\alpha_{i+1}$, as shown on the left-hand side of
Figure~\ref{F:gamma-delta}.

\medskip
We also consider two simple closed curves $\delta_3$ and $\delta_6$, which appear figure-eight shaped in our crosscap model. The curve $\delta_3$ passes through the crosscaps
$
\alpha_2,\ \alpha_3,\ \alpha_4,\ \alpha_3
$
in this order, while $\delta_6$ passes through
$
\alpha_5,\ \alpha_6,\ \alpha_7,\ \alpha_6.
$
These two curves are depicted on the right-hand side of Figure~\ref{F:gamma-delta}.

We fix an orientation of $\Sigma_N$ so that the small
arrows in Figure~\ref{F:gamma-delta} indicate positive
Dehn twists along the corresponding curves.

\begin{figure}[h]
\includegraphics[height=1.5in]{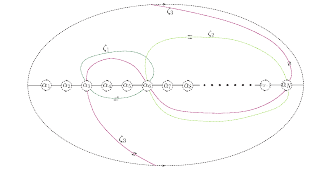}
\caption{The simple closed curves
$\zeta_1,\zeta_2,\zeta_3$.}
\label{F:zeta}
\end{figure}

We consider three additional simple closed curves
$\zeta_1,\zeta_2,\zeta_3$, depicted in
Figure~\ref{F:zeta}.
The curve $\zeta_1$ passes through the crosscaps
$\alpha_3$ and $\alpha_6$, while $\zeta_2$ passes
through $\alpha_6$ and $\alpha_N$.
The curve $\zeta_3$ passes through $\alpha_3$,
$\alpha_6$, $\alpha_N$, and the original crosscap
coming from $\rptwo$.

From the curves introduced above, we select the
following collection of $N$ simple closed curves:
\[
\mathcal{D}_N :=
\{\zeta_1,\zeta_2,\zeta_3,
\gamma_1,\delta_3,\gamma_4,\delta_6,
\gamma_7,\gamma_8,\dots,\gamma_{N-1}\}.
\]

\subsection{The configuration graph of $\mathcal{D}_N$}
\begin{figure}[h]
\includegraphics[height=1.5in]{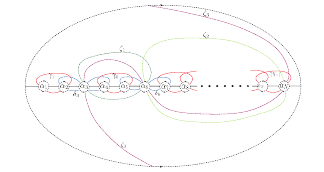}
\caption{The collection of simple closed curves
$\mathcal{D}_N$ on $\Sigma_N$.}
\label{F:allC}
\end{figure}

\begin{figure}[h]
\includegraphics[width=3.5in]{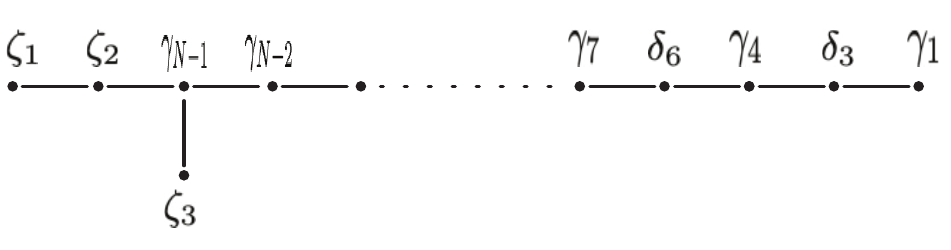}
\caption{The configuration graph of $\mathcal{D}_N$, which is the Coxeter graph of type $E_N$.}
\label{F:En}
\end{figure}

Figure~\ref{F:allC} depicts all $N$ simple closed curves in $\mathcal{D}_N$. Their intersection pattern determines the configuration graph shown in Figure~\ref{F:En}, which is the Coxeter graph of type $E_N$.

\medskip
Furthermore, the collection $\mathcal{D}_N$ fills $\Sigma_N$. We summarize these observations in the following lemma.

\begin{lem}\label{L:configuration}
The collection $\mathcal{D}_N$ fills $\Sigma_N$, and its configuration graph is the Coxeter graph of type $E_N$.
\end{lem}

\medskip
Since the configuration graph of $\mathcal{D}_N$ is bipartite, we can decompose $\mathcal{D}_N$ into two multicurves
\[
\mathcal{D}_N=\mathcal{D}_A\sqcup\mathcal{D}_B,
\]
where the curves within each multicurve are pairwise
disjoint. 

\medskip
Since $\mathcal{D}_N$ fills $\Sigma_N$ and its
configuration graph is a tree with exactly one
trivalent vertex, we may apply the uniqueness result
of Leininger \cite[Proposition~2.1]{Leininger:2004}.
Hence there is a homeomorphism
\[
\Psi_N:\Sigma_N\longrightarrow S_{g,n},
\]
taking $\mathcal{D}_N$ to a standard configuration
of type $E_N$ on the closed orientable surface $S_g$
with a marked point in each complementary region.
Here $g=\lfloor N/2\rfloor$, and $n=1$ or $2$
according as $N$ is even or odd.

\begin{figure}[h]
\includegraphics[height=0.5in]{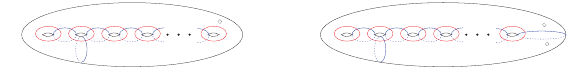}
\caption{A standard configuration of type $E_N$ on $S_g$.
The dotted circles indicate the marked points.
The left-hand figure corresponds to the case where $N$
is even, and the right-hand figure corresponds to the
case where $N$ is odd.}
\label{F:Encurves}
\end{figure}

We call the image $\Psi_N(\mathcal{D}_N)$ a
\emph{standard configuration of type $E_N$}.
Figure~\ref{F:Encurves} illustrates such a configuration.

\subsection{Dehn twists associated with the $E_N$-curves}

For each $\eta\in\mathcal{D}_N$, let $T_\eta$ denote
the positive Dehn twist along $\eta$. We denote by
$G_N$ the subgroup of $\mcg(\Sigma_N)$ generated by
these Dehn twists:
\[
G_N = \langle T_\eta : \eta\in\mathcal{D}_N\rangle
\subseteq \mcg(\Sigma_N).
\]

Since the configuration graph of $\mathcal{D}_N$ is
of type $E_N$, the corresponding Dehn twists satisfy
the defining braid and commutation relations of the
Artin group of type $E_N$. Thus we have two natural
epimorphisms
\[
W(E_N)
\overset{\pi_W}{\twoheadleftarrow}
A(E_N)
\overset{\pi_T}{\twoheadrightarrow}
G_N \subseteq \mcg(\Sigma_N),
\]
where $A(E_N)$ and $W(E_N)$ denote the Artin group
and the Coxeter group of type $E_N$, respectively.

\medskip
Recall that the induced actions of the corresponding
complex rational surface automorphisms on their
N\'eron--Severi groups are represented by elements
of $W(E_N)$. The appearance of the same Coxeter graph
in these two settings provides a natural framework
for relating the action on the N\'eron--Severi group
to the mapping class of the associated homeomorphism
on $\Sigma_N$.

\medskip

In the following section, we show that the mapping
classes associated with all orbit data in $\Omega_2(N)$
belong to $G_N$ by providing explicit factorizations
in these Dehn twists.

\medskip
We now compute the induced actions of the Dehn twists
$T_\eta$, $\eta\in\mathcal{D}_N$, on the free group
$\mathbb{F}_N$. As in Section~\ref{S:fun}, we use
reading curves with respect to the same free basis
$\{\alpha_i:1\leq i\leq N\}$ of $\pi_1(\Sigma_N)$.

\subsubsection{Induced actions on the free group}\label{SSS:twistaction}

Using the reading curves on $\hat X_{(1,1,N-2)}$
shown in Figure~\ref{F:gen}, we compute the induced
actions of the Dehn twists on the fundamental group.
Via the identifications established in
Sections~\ref{SS:homeo} and \ref{SS:funaction}, we
express these actions in terms of the free basis
$\{\alpha_1,\dots,\alpha_N\}$ of $\mathbb{F}_N$.

\medskip
Since the computation follows essentially the same
procedure as in Section~\ref{SS:coxeter}, we simply
state the resulting formulas. In each of the following
formulas, the generators not explicitly listed are fixed.

\medskip
For the Dehn twists along $\zeta_1,\zeta_2,\zeta_3$,
we have
\[
\begin{aligned}
&T_{\zeta_1*}:\quad
\left\{
\begin{aligned}
&\alpha_3 \mapsto \alpha_3\alpha_6^{-1}\alpha_3,\\
&\alpha_6 \mapsto \alpha_3,\\
&\alpha_i \mapsto
\alpha_3\alpha_6^{-1}\alpha_i\alpha_6^{-1}\alpha_3,
\quad i=4,5,
\end{aligned}
\right.\\[6pt]
&T_{\zeta_2*}:\quad
\left\{
\begin{aligned}
&\alpha_6 \mapsto \alpha_6\alpha_N^{-1}\alpha_6,\\
&\alpha_N \mapsto \alpha_6,\\
&\alpha_i \mapsto
\alpha_6\alpha_N^{-1}\alpha_i\alpha_N^{-1}\alpha_6,
\quad 7\leq i\leq N-1,
\end{aligned}
\right.
\end{aligned}
\]
and
\[
T_{\zeta_3*}:\quad
\left\{
\begin{aligned}
&\alpha_i \mapsto
\alpha_i\alpha_3^{-1}\alpha_6\alpha_N^{-1},
\quad i=1,2,\\
&\alpha_i \mapsto
\alpha_3\alpha_N\alpha_6^{-1}\alpha_i,
\quad i=4,5,\\
&\alpha_i \mapsto
\alpha_i\alpha_N^{-1}\alpha_3^{-1}\alpha_6,
\quad 7\leq i\leq N-1.
\end{aligned}
\right.
\]

\medskip
For the Dehn twists along $\delta_3$ and $\delta_6$, we have 
\[ 
\begin{aligned}
&T_{\delta_3*}: \quad \left\{ 
\begin{aligned}
& \alpha_2 \mapsto \alpha_2 \alpha_3^{-1} \alpha_4 \alpha_3^{-1} \alpha_2,\\
&\alpha_4 \mapsto \alpha_3 \alpha_2^{-1} \alpha_3\\
\end{aligned}
\right.\\[6pt]
&T_{\delta_6*}: \quad \left\{ 
\begin{aligned}
& \alpha_5 \mapsto \alpha_5 \alpha_6^{-1} \alpha_7 \alpha_6^{-1} \alpha_5,\\
&\alpha_7 \mapsto \alpha_6 \alpha_5^{-1} \alpha_6\\
\end{aligned}
\right.
\end{aligned}\]

\medskip
For the Dehn twists along $\gamma_i$, $i=1, \dots, N-1$, we have 
\[ T_{\gamma_i*}: \quad 
\left\{ 
\begin{aligned} 
&\alpha_i \mapsto \alpha_i \alpha_{i+1}^{-1} \alpha_i,\\
&\alpha_{i+1} \mapsto \alpha_i.  \end{aligned} \right.\]

\medskip
Notice that the four curves $\gamma_2,\gamma_3,
\gamma_5,\gamma_6$ do not belong to $\mathcal{D}_N$.
The Dehn twists along these curves will be useful
in our subsequent factorizations.
The following lemma shows that all four twists
belong to $G_N$.

\begin{lem}\label{L:gamma_fac}
For $i=2,3,5,6$, the Dehn twist $T_{\gamma_i}$
belongs to $G_N$. More precisely, we have
\[
\begin{aligned}
T_{\gamma_6}
&= P_N T_{\zeta_2} P_N^{-1},\\
T_{\gamma_5}
&= T_{\delta_6} T_{\gamma_6} T_{\delta_6}^{-1},\\
T_{\gamma_3}
&= (T_{\gamma_4}T_{\gamma_5})T_{\zeta_1}
   (T_{\gamma_4}T_{\gamma_5})^{-1},\\
T_{\gamma_2}
&= T_{\delta_3} T_{\gamma_3} T_{\delta_3}^{-1},
\end{aligned}
\]
where
\[
P_N := T_{\gamma_7}T_{\gamma_8}\cdots T_{\gamma_{N-1}}.
\]
\end{lem}

\begin{proof}
For $1\leq p<q\leq N$, let $Z_{p,q}$ denote the
endomorphism of $\mathbb{F}_N$ given by
\[
Z_{p,q}:\quad
\left\{
\begin{aligned}
&\alpha_p\mapsto\alpha_p\alpha_q^{-1}\alpha_p,\\
&\alpha_q\mapsto\alpha_p,\\
&\alpha_i\mapsto
\alpha_p\alpha_q^{-1}\alpha_i\alpha_q^{-1}\alpha_p,
\quad p<i<q,
\end{aligned}
\right.
\]
fixing all other generators. Observe that
\[
T_{\zeta_1*}=Z_{3,6},\qquad
T_{\zeta_2*}=Z_{6,N},\qquad
T_{\gamma_i*}=Z_{i,i+1}.
\]
By direct computation, we have
\[
T_{\gamma_{q-1}*}Z_{p,q}
T_{\gamma_{q-1}*}^{-1}=Z_{p,q-1}
\]
for $q\geq p+2$. Repeated application of this identity
gives the first and third identities at the level of
the induced actions on $\mathbb{F}_N$.

Similarly, direct computation gives
\[
T_{\delta_j*}T_{\gamma_j*}T_{\delta_j*}^{-1}
=T_{\gamma_{j-1}*},\qquad j=3,6.
\]
The desired identities in $\mcg(\Sigma_N)$ now follow
from the Dehn--Nielsen--Baer theorem.
\end{proof}

Consequently, all the Dehn twists introduced in
this section belong to $G_N$. In the subsequent
factorizations, we freely use the twists
$T_{\gamma_i}$, $1\leq i\leq N-1$, replacing them
by the expressions in Lemma~\ref{L:gamma_fac}
when necessary.

\section{Mapping class factorization}\label{S:MCF}
Using the identification established in
Section~\ref{SS:homeo}, we regard $\hat h_\ob$ as
a homeomorphism of $\Sigma_N$. In this section, for each $\omega=(\ob;(1\,2\,3))
\in\Omega_2(N)$, we construct a product of Dehn twists
\[
T_\ob :=
T_{\eta_1}^{\epsilon_1}\cdots T_{\eta_k}^{\epsilon_k},
\qquad
\eta_j\in\mathcal{D}_N,\quad \epsilon_j\in\{1,-1\},
\]
such that
\[
[T_{\ob *}]=[\hat h_{\ob *}]
\quad\text{in }\operatorname{Out}(\mathbb{F}_N).
\]
By the extended Dehn--Nielsen--Baer theorem, it follows that
\[
[T_\ob]=[\hat h_\ob]\quad\text{in }\mcg(\Sigma_N).
\]
Consequently, $[\hat h_\ob]\in G_N$ for every
$\omega\in\Omega_2(N)$.

\subsection{The Coxeter case: $n_1=n_2=1$}\label{S:mcf11n}

Consider the product of Dehn twists
\[
T_{(1,1,n_3)} :=
T_{\gamma_1} T_{\delta_3} T_{\gamma_4} T_{\delta_6}
T_{\gamma_7}\cdots T_{\gamma_{N-1}}
T_{\zeta_3} T_{\zeta_2} T_{\zeta_1}.
\]
Note that each of the $N$ positive Dehn twists
associated with $\mathcal{D}_N$ appears exactly once
in this product.

Using the formulas in Section~\ref{SSS:twistaction}
and Appendix~\ref{S:action}, we directly verify that
\[
T_{(1,1,n_3)*} = \hat h_{(1,1,n_3)*}
\quad\text{in } \operatorname{Aut}(\mathbb{F}_N).
\]
Consequently,
\[
[T_{(1,1,n_3)}]=[\hat h_{(1,1,n_3)}]
\quad\text{in }\mcg(\Sigma_N).
\]

\subsection{From $(1,1,n_3)$ to $(1,2,n_3-1)$}
\label{SS:mcf12n}

Consider the product of Dehn twists
\[
T_{(1,2,n_3-1)} :=
T_{\gamma_5}T_{(1,1,n_3)}T_{\gamma_6}.
\]
Although $\gamma_5,\gamma_6\notin\mathcal{D}_N$,
Lemma~\ref{L:gamma_fac} ensures that
$[T_{\gamma_5}],[T_{\gamma_6}]\in G_N$.

Using the formulas in Section~\ref{SSS:twistaction}
and Appendix~\ref{S:action}, we directly verify that
\[
T_{(1,2,n_3-1)*} = \hat h_{(1,2,n_3-1)*}
\quad\text{in }\operatorname{Aut}(\mathbb{F}_N).
\]

\subsection{General cases}\label{SS:Gcase}

Fix $N\geq 10$ and let $m=N-2$. Starting with the Coxeter case $(1,1,m)$, we obtain
the factorizations for all other orbit data in
$\Omega_2(N)$ inductively, following the scheme below.

\medskip
\begin{center}
\begin{tabular}{ c c c c c c c c c c}
$(1,1,m)$  &  & &&&&&&&  \\ 
$\downarrow$ & &  &&&&&&&  \\ 
$(1,2,m-1)$ &  &    &&&&&&&  \\ 
$\downarrow$ & &&&&&&&  \\ 
$(1,3,m-2) $ & $\to$ & $(2,3,m-3)$& $\to$ & $(3,3,m-4)$ &&&&&  \\ 
$\downarrow$ &          &  $\downarrow$&         & $\downarrow$ &&&&&  \\ 
$(1,4,m-3)$ &            &  $(2,4,m-4)$ &         & $(3,4,m-5)$ &$\to$& $(4,4,m-6)$ &&&  \\ 
$\downarrow$ &           & $\downarrow$ &          &$\downarrow$ && $\downarrow$&&&  \\ 
$\vdots$ &                     & $\vdots$     &               & $\vdots$ &&$(4,5,m-7)$&$\to$&&  \\ 
$\vdots$ &                     & $\vdots$     &                 &&&$\downarrow$&&$\ddots$&  \\ 
$\vdots$ &                     & $\vdots$     &                  &&&$\vdots$&&&  \\ 
$\vdots$ &             & $\vdots$     &                &&&&&&  \\  
$\downarrow$ &         & $\downarrow$              &   &&&&&&  \\ 
                    $(1, m/2, m/2+1)$        &           & $(2, m/2,m/2)$       &        &&&&&&  \\ 
                            &           &        &        &            &&&&&  \\                             
\end{tabular}
\end{center}
Recall that orbit data with orbit lengths
$(1,n,n)$, $(2,2,n)$, or $(n,n,n)$ are excluded
from $\Omega_2^*$.

\medskip

In the following subsections, we give the Dehn twist
factorizations for each inductive step.
The identities between the induced automorphisms
are verified by direct computation using the formulas
in Section~\ref{SSS:twistaction} and
Appendix~\ref{S:action}.

\medskip
\subsubsection{From $(1,2,m-1)$ to $(1,3,m-2)$}\label{SSS:13}

\[ T_{(1,3,m-2)} := T_{\gamma_4} T_{(1,2,m-1)}T_{\gamma_7}. \]

\medskip

\subsubsection{From $(1,k-1,m+2-k)$ to $(1,k,m+1-k)$ with $4\le k <m/2$}\label{SSS:1k}

\[ T_{(1,k,m+1-k)} := T_{(1,k-1,m+2-k)} T_{\gamma_{2k}}T_{\gamma_{2k+1}}. \]

\medskip
\subsubsection{From $(1,m/2-1,m/2+2)$ to $(1,m/2,m/2+1)$}\label{SSS:1m2}

Suppose $m$ is even. Let
\[
T_{(1,m/2,m/2+1)} :=
T_{\gamma_3}^{-1}
T_{(1,m/2-1,m/2+2)}
T_{\gamma_m}T_{\gamma_{m+1}}T_{\gamma_3}.
\]
Then
\[
T_{(1,m/2,m/2+1)*}
=\hat h_{(1,m/2,m/2+1)*}.
\]
In this case, let
\[
\widetilde T_{(1,m/2,m/2+1)} :=
T_{(1,m/2-1,m/2+2)}
T_{\gamma_m}T_{\gamma_{m+1}}.
\]
In particular, the mapping class of
$\hat h_{(1,m/2,m/2+1)}$ is conjugate to that of
$\widetilde T_{(1,m/2,m/2+1)}$.

\medskip

\subsubsection{From $(1,3,m-2)$ to $(2,3,m-3)$ }\label{SSS:13to23}

\[ T_{(2,3,m-3)} := T_{\gamma_3}T_{\gamma_2}T_{(1,3,m-2)}T_{\gamma_3} T_{\gamma_4}. \]

\medskip
\subsubsection{From $(k-1,k,m+3-2k)$ to $(k,k,m+2-2k)$}\label{SSS:tokk}

Suppose $k\geq 3$ and $3k<m+2$. Then
\[
T_{(k,k,m+2-2k)} :=
T_{(k-1,k,m+3-2k)}
T_{\gamma_{3k-1}}
T_{\gamma_{3k-4}}
T_{\gamma_{3k-3}}
T_{\gamma_{3k-2}}.
\]

\medskip
\subsubsection{From $(k,k+j-1,m+3-2k-j)$ to
$(k,k+j,m+2-2k-j)$}\label{SSS:kplusj}

Suppose $k\geq 2$ and
\[
1\leq j<\frac{m+2-3k}{2},
\qquad (k,j)\neq(2,1).
\]
Then
\[
T_{(k,k+j,m+2-2k-j)} :=
T_{(k,k+j-1,m+3-2k-j)}
T_{\gamma_{3k+2j-2}}
T_{\gamma_{3k+2j-1}}.
\]

\medskip

\subsubsection{From $(k, (m-k)/2, (m-k)/2+2)$ to $(k, (m-k+2)/2, (m-k+2)/2)$ with $k\ge2$ and $3k \le m$}\label{SSS:tokmm}
Suppose  $m-k$ is even. Then
\[ T_{(k, (m-k+2)/2, (m-k+2)/2)} := T_{\gamma_2}^{-1} T_{(k, (m-k)/2, (m-k)/2+2)} T_{\gamma_m}T_{\gamma_{3k-1}}T_{\gamma_{m+1}}  .\]

\subsection{The structure of the inductive factorizations.}

For each $\omega=(\ob;(1\,2\,3))\in\Omega_2(N)$,
the positions of the first and last exceptional curves
in the three orbits,
\[
a_1,b_1,c_1,\qquad a_{n_3},b_{n_1},c_{n_2},
\]
play distinguished roles in determining the induced
action $\hat h_{\ob *}$ on $\mathbb{F}_N$.

Since $N$ is fixed, we study the transition from one
orbit datum to another by examining how the positions
of these distinguished curves change in the cyclic
ordering of the crosscaps.

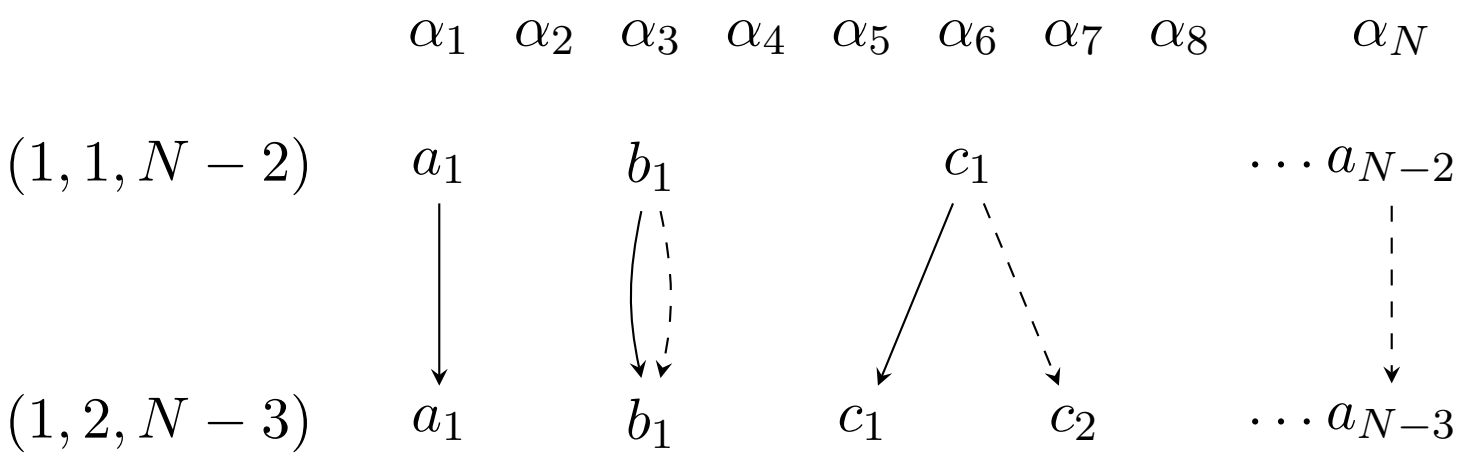
\begin{figure}[h]
\centering
\begin{tikzpicture}[x=0.7cm,y=0.85cm,>=stealth]

% Labels for the positions in the cyclic order
\foreach \i in {1,...,8}
    \node at (\i,2) {$\alpha_{\i}$};
\node at (10,2) {$\alpha_N$};

% Top row: (1,1,N-2)
\node (a1t) at (1,1) {$a_1$};
\node (b1t) at (3,1) {$b_1$};
\node (c1t) at (6,1) {$c_1$};
\node at (9,1) {$\cdots$};
\node (aNt) at (10,1) {$a_{N-2}$};

% Bottom row: (1,2,N-3)
\node (a1b) at (1,-1) {$a_1$};
\node (b1b) at (3,-1) {$b_1$};
\node (c1b) at (5,-1) {$c_1$};
\node (c2b) at (7,-1) {$c_2$};
\node at (9,-1) {$\cdots$};
\node (aNb) at (10,-1) {$a_{N-3}$};

% Labels on the left
\node[left] at (0,1)  {$(1,1,N-2)$};
\node[left] at (0,-1) {$(1,2,N-3)$};

% Solid arrows: initial exceptional curves
\draw[->] (a1t) -- (a1b);
\draw[->] (b1t) to[bend right=12] (b1b);
\draw[->] (c1t) -- (c1b);

% Dashed arrows: terminal exceptional curves
\draw[->,dashed] (b1t) to[bend left=12] (b1b);
\draw[->,dashed] (c1t) -- (c2b);
\draw[->,dashed] (aNt) -- (aNb);

\end{tikzpicture}
\caption{Transition from $(1,1,N-2)$ to $(1,2,N-3)$.
Solid arrows indicate the correspondence of the initial
exceptional curves, while dashed arrows indicate the
correspondence of the terminal exceptional curves.}
\label{F:transition1}
\end{figure}

For instance, the cyclic order for $(1,1,N-2)$ is
given by
\[
a_1-a_2-b_1-a_3-a_4-c_1-a_5-a_6-\cdots-a_{N-2},
\]
while the cyclic order for $(1,2,N-3)$ is given by
\[
a_1-a_2-b_1-a_3-c_1-a_4-c_2-a_5-a_6-\cdots-a_{N-3}.
\]
Thus, under this transition, the position of the
terminal exceptional curve in the $c$-orbit changes
from $\alpha_6$ to $\alpha_7$, while that of the
initial exceptional curve changes from $\alpha_6$
to $\alpha_5$. The positions of all other
distinguished curves remain unchanged. This transition is illustrated schematically in
Figure~\ref{F:transition1}.

\medskip

\medskip
The change in the position of the terminal exceptional
curve suggests precomposition by $T_{\gamma_6*}$,
while that of the initial exceptional curve suggests
postcomposition by $T_{\gamma_5*}$.

Recall that
\[
T_{\gamma_i*}:\quad
\left\{
\begin{aligned}
&\alpha_i\mapsto
\alpha_i\alpha_{i+1}^{-1}\alpha_i,\\
&\alpha_{i+1}\mapsto\alpha_i,
\end{aligned}
\right.
\]
fixing all other generators. Notice also that
\[
T_{\gamma_i*}(\alpha_{i+1}\alpha_i^{-1})
=\alpha_{i+1}\alpha_i^{-1}.
\]

\medskip
Let
\[
H=\hat h_{(1,1,N-2)*},\qquad
P=T_{\gamma_5*},\qquad Q=T_{\gamma_6*}.
\]
By direct computation, we obtain
\[
\begin{aligned}
(P\circ H\circ Q)(\alpha_1)
&=\alpha_1\alpha_2^{-1}\alpha_3\alpha_5^{-1},\\
(P\circ H\circ Q)(\alpha_2)
&=\alpha_1\alpha_3^{-1}\alpha_4\alpha_5^{-1},\\
(P\circ H\circ Q)(\alpha_3)
&=\alpha_1,\\
(P\circ H\circ Q)(\alpha_i)
&=\alpha_1\alpha_{i+2}\alpha_5^{-1}\alpha_3,
\quad i=4,5,6,\\
(P\circ H\circ Q)(\alpha_7)
&=\alpha_3,\\
(P\circ H\circ Q)(\alpha_i)
&=\alpha_5\alpha_{i+1}^{-1}\alpha_1^{-1}\alpha_3,
\quad 8\leq i\leq N-1,\\
(P\circ H\circ Q)(\alpha_N)
&=\alpha_5.
\end{aligned}
\]
Comparing these formulas with the induced action
given in Appendix~\ref{S:action}, we obtain
\[
\hat h_{(1,2,N-3)*}
=T_{\gamma_5*}\circ
\hat h_{(1,1,N-2)*}\circ T_{\gamma_6*}.
\]

\medskip
In the preceding example, the positions of the initial
and terminal exceptional curves change in only one
orbit, namely the $c$-orbit. This leads to pre- and
postcomposition by individual Dehn twists.

We now consider a transition involving changes in two
exceptional orbits, namely, the transition from
$(1,3,N-4)$ to $(2,3,N-5)$. In this case, the positions
of the initial exceptional curves in both the $b$-
and $c$-orbits change, as does the position of the
terminal exceptional curve in the $b$-orbit.

This transition is illustrated in the following
schematic diagram, where solid and dashed arrows
indicate the correspondence of initial and terminal
exceptional curves, respectively.

\begin{center}
\begin{tikzpicture}[x=0.7cm,y=0.85cm,>=stealth]

% Labels for the positions in the cyclic order
\foreach \i in {1,...,8}
    \node at (\i,2) {$\alpha_{\i}$};
\node at (10,2) {$\alpha_N$};

% Orbit data (1,3,N-4)
\node (a1) at (1,1) {$a_1$};
\node (b1) at (3,1) {$b_1$};
\node (c1) at (4,1) {$c_1$};
\node (c3) at (8,1) {$c_3$};
\node at (9,1) {$\cdots$};
\node (aN) at (10,1) {$a_{N-4}$};

% Orbit data (2,3,N-5)
\node (A1) at (1,-1) {$a_1$};
\node (B1) at (2,-1) {$b_1$};
\node (C1) at (3,-1) {$c_1$};
\node (B2) at (5,-1) {$b_2$};
\node (C3) at (8,-1) {$c_3$};
\node at (9,-1) {$\cdots$};
\node (AN) at (10,-1) {$a_{N-5}$};

\node[left] at (0,1)  {$(1,3,N-4)$};
\node[left] at (0,-1) {$(2,3,N-5)$};

% Correspondence of initial exceptional curves
\draw[->] (a1) -- (A1);
\draw[->] (b1) -- (B1);
\draw[->] (c1) -- (C1);

% Correspondence of terminal exceptional curves
\draw[->,dashed] (b1) -- (B2);
\draw[->,dashed] (c3) -- (C3);
\draw[->,dashed] (aN) -- (AN);

\end{tikzpicture}
\end{center}

The change in the position of the terminal exceptional
curve $b_{n_1}$ suggests precomposition, as in the
previous example. On the other hand, the changes in
the positions of the initial exceptional curves
$b_1$ and $c_1$ suggest postcomposition:
\[
b_1:\alpha_3\longrightarrow\alpha_2,\qquad
c_1:\alpha_4\longrightarrow\alpha_3.
\]

Let 
\[ P= (T_{\gamma_3} T_{\gamma_2})_*, \qquad Q=(T_{\gamma_3} T_{\gamma_4})_*.\]
Then we have 
\[
P:\quad
\left\{
\begin{aligned}
&\alpha_4\mapsto \alpha_3\\
&\alpha_3\mapsto \alpha_2\\
&\alpha_2\mapsto\alpha_2 \alpha_3^{-1} \alpha_4 \alpha_3^{-1} \alpha_2
\end{aligned}
\right. \qquad Q:\quad
\left\{
\begin{aligned}
&\alpha_5\mapsto \alpha_3\\
&\alpha_4\mapsto \alpha_3 \alpha_5^{-1} \alpha_3\\
&\alpha_3\mapsto \alpha_3 \alpha_4^{-1} \alpha_3\\
\end{aligned}
\right. 
\]

Checking directly, we see that 
\[ \hat h_{(2,3,N-5)*} = P \circ \hat h_{(1,3,N-4)*} \circ Q.\]

\medskip

%We use the same principle in the remaining transitions:
%by tracking the changes in the positions of the initial
%and terminal exceptional curves, we identify suitable
%products of Dehn twists whose induced actions are used
%to precompose or postcompose the given automorphism
%of $\mathbb{F}_N$.

\begin{rem}
The key observation is that the cyclic ordering of
the exceptional curves encodes the induced automorphism
of $\mathbb{F}_N$.
By tracking the changes in the positions of the initial
and terminal exceptional curves, we can identify suitable
products of Dehn twists whose induced actions are used
to precompose or postcompose the given automorphism.
This is the principle underlying the inductive
factorizations presented in Section~\ref{SS:Gcase}.
\end{rem}

\medskip
Combining all the cases, we obtain the following theorem.

\begin{thm}\label{T:MCF}
For each $N\geq 10$, there exists a collection
$\mathcal{D}_N$ of $N$ simple closed curves filling
$\Sigma_N$ whose configuration graph is of type $E_N$,
such that for every $\omega=(\ob;(1\,2\,3))\in\Omega_2(N)$,
we have
\[
[\hat h_\ob]=[T_\ob]\quad\text{in }\mcg(\Sigma_N),
\]
where
\[
T_\ob=T_{\eta_1}^{\epsilon_1}\cdots
T_{\eta_k}^{\epsilon_k},
\qquad
\eta_j\in\mathcal{D}_N,\quad
\epsilon_j\in\{1,-1\},
\]
and $T_\eta$ denotes the positive Dehn twist along $\eta$.
Explicit inductive formulas for $T_\ob$ are given in
Sections~\ref{S:mcf11n}--\ref{SSS:tokmm}.

In particular, for every $\omega\in\Omega_2(N)$,
\[
[\hat h_\ob]\in G_N
=\langle T_\eta:\eta\in\mathcal{D}_N\rangle
\subseteq\mcg(\Sigma_N).
\]
\end{thm}

\section{Common Artin lifts of the Picard action and the mapping class}\label{S:Artin}
\begin{figure}[h]
\includegraphics[width=2.5in]{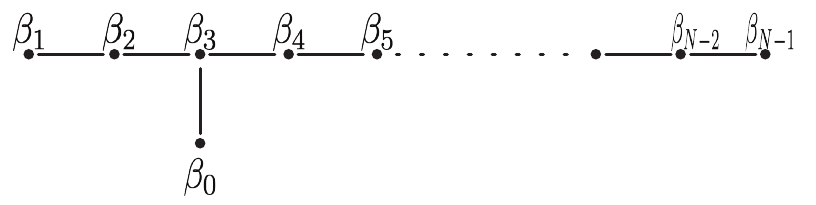}
\caption{The Coxeter graph of type $E_N$ with the
standard generators $\beta_0,\dots,\beta_{N-1}$
of the Artin group $A(E_N)$.}
\label{F:Artin}
\end{figure}

Since the configuration graph of $\mathcal{D}_N$ is
the Coxeter graph of type $E_N$, we identify the curves
in $\mathcal{D}_N$ with the standard generators of the
Artin group $A(E_N)$.
Let $\beta_0,\dots,\beta_{N-1}$ denote the generators
of $A(E_N)$, indexed as shown in Figure~\ref{F:Artin}.

\subsection{From $A(E_N)$ to $G_N$}\label{SS:piT}
The Dehn twists along the curves in $\mathcal{D}_N$
satisfy the defining braid and commutation relations
of $A(E_N)$. Thus we have an epimorphism
\[
\pi_T:A(E_N)\twoheadrightarrow G_N
\]
defined by
\[
\pi_T:\quad
\left\{
\begin{aligned}
&\beta_0 \mapsto T_{\zeta_3},\\
&\beta_1 \mapsto T_{\zeta_1},\\
&\beta_2 \mapsto T_{\zeta_2},\\
&\beta_i \mapsto T_{\gamma_{N+2-i}},
\qquad i=3,\dots,N-5,\\
&\beta_{N-4} \mapsto T_{\delta_6},\\
&\beta_{N-3} \mapsto T_{\gamma_4},\\
&\beta_{N-2} \mapsto T_{\delta_3},\\
&\beta_{N-1} \mapsto T_{\gamma_1}.
\end{aligned}
\right.
\]

\medskip
Although $\pi_T$ is not injective \cite{Wajnryb:1999}, the explicit
mapping class factorizations in Section~\ref{S:MCF}
allow us to construct an element $B_\ob\in A(E_N)$
by replacing each Dehn twist in $T_\ob$ with its
chosen Artin lift. Thus
\[
\pi_T(B_\ob)=[T_\ob]=[\hat h_\ob]
\quad\text{in }\mcg(\Sigma_N).
\]
We refer to $B_\ob$ as the \emph{Artin lift} of
$\hat h_\ob$ associated with our factorization.

\medskip
Using Lemma~\ref{L:gamma_fac}, we construct Artin lifts
of the Dehn twists along the four curves
$\gamma_2,\gamma_3,\gamma_5,\gamma_6$ not belonging
to $\mathcal{D}_N$.

\medskip
Let
\[
B_P := \beta_{N-5}\beta_{N-6}\cdots\beta_3.
\]
Then $\pi_T(B_P)=P_N$. We define
\[
\begin{aligned}
B_6 &:= B_P\beta_2 B_P^{-1},\\
B_5 &:= \beta_{N-4}B_6\beta_{N-4}^{-1},\\
B_3 &:= (\beta_{N-3}B_5)\beta_1
        (\beta_{N-3}B_5)^{-1},\\
B_2 &:= \beta_{N-2}B_3\beta_{N-2}^{-1}.
\end{aligned}
\]
By Lemma~\ref{L:gamma_fac}, these elements satisfy
\[
\pi_T(B_i)=T_{\gamma_i},
\qquad i=2,3,5,6.
\]

\subsection{From $A(E_N)$ to $W(E_N)$}\label{SS:piW}
On the other hand, imposing the additional relations
$\beta_i^2=1$, $i=0,\dots,N-1$, gives the canonical
epimorphism
\[
\pi_W:A(E_N)\twoheadrightarrow W(E_N).
\]
We denote the standard generators of $W(E_N)$ by
\[
s_i:=\pi_W(\beta_i),\qquad i=0,\dots,N-1.
\]

\medskip
The Coxeter group $W(E_N)$ acts on the Minkowski lattice
with basis $\{e_0,e_1,\dots,e_N\}$ equipped with the
bilinear form
\[
(e_0,e_0)=1,\qquad
(e_i,e_i)=-1 \quad \text{for } i\geq 1,\qquad
(e_i,e_j)=0 \quad \text{for } i\neq j.
\]
The standard generators $s_i$ are the reflections
associated with the simple roots
\[
r_0=e_0-e_1-e_2-e_3,\qquad
r_i=e_i-e_{i+1},\quad i=1,\dots,N-1.
\]

The parabolic subgroup generated by $s_1,\dots,s_{N-1}$
is isomorphic to the symmetric group $S_N$, acting by
permutations of $e_1,\dots,e_N$ and fixing $e_0$.
We use cycle notation for permutations:
\[
(i_1\ i_2\ \cdots\ i_k):
\quad e_{i_j}\mapsto e_{i_{j+1}},\quad j=1,\dots,k-1,
\qquad e_{i_k}\mapsto e_{i_1}.
\]
In particular, each generator $s_i$, $i\geq 1$,
is a transposition of two consecutive basis elements:
\[
s_i=(i\ i+1).
\]

Furthermore, direct computation gives
\[
\begin{aligned}
\pi_W(B_6)&=(N-4\ \ 2),&
\pi_W(B_5)&=(N-3\ \ 2),\\
\pi_W(B_3)&=(N-2\ \ 1),&
\pi_W(B_2)&=(N-1\ \ 1).
\end{aligned}
\]

In particular, the chosen Artin lifts of all the
Dehn twists introduced in Section~\ref{SSS:twistaction},
except for $T_{\zeta_3}$, project to transpositions
under $\pi_W$.

\subsection{Coxeter projections of the Artin lifts}
\label{SS:ArtinProjection}

We now investigate the image of $B_\ob$ under the
canonical epimorphism $\pi_W$.
Recall that in the Coxeter case, the factorization
$T_{(1,1,N-2)}$ contains $T_{\zeta_3}$ exactly once.
Furthermore, all the subsequent inductive factorizations
in Section~\ref{S:MCF} involve only the addition of
twists along the curves $\gamma_i$ and their inverses.

\medskip
Consequently, each of our Artin lifts $B_\ob$ can be
written in the form
\[
B_\ob=U_\ob\beta_0 V_\ob,
\]
where $U_\ob$ and $V_\ob$ belong to the standard
parabolic subgroup generated by
$\beta_1,\dots,\beta_{N-1}$.

\medskip
Let
\[
p_\ob:=\pi_W(U_\ob),\qquad
q_\ob:=\pi_W(V_\ob).
\]
Then $p_\ob,q_\ob\in S_N$, and
\[
\pi_W(B_\ob)=p_\ob s_0 q_\ob.
\]
In particular,
\[
q_\ob\pi_W(B_\ob)q_\ob^{-1}
=\rho_\ob s_0,
\qquad \rho_\ob:=q_\ob p_\ob.
\]
Thus, to identify the Coxeter projection of $B_\ob$
up to conjugacy, it suffices to determine the
permutation $\rho_\ob$.

\subsubsection{Connection to orbit data}\label{SSS:toOrbitD}

Recall that the homeomorphism $\hat h_\ob$ on $\Sigma_N$
arises from a complex rational surface automorphism $H$
lifting $f_\ob^{-1}$ on a rational surface $X$.
The orbit data $\omega$ determines the induced action
$H_*$ on $\pic X$, which can be identified with an
element of $W(E_N)$.

\medskip
With a suitable choice of a geometric basis for $\pic X$,
we can write
\[
H_*=\mu_\ob s_0,
\]
where $\mu_\ob\in S_N$ is an $N$-cycle of the form
\[
\mu_\ob=(1\ \cdots\ 3\ \cdots\ 2\ \cdots).
\]
More precisely, there are $n_1-1$ indices between
$2$ and $1$, $n_2-1$ indices between $3$ and $2$,
and $n_3-1$ indices between $1$ and $3$ in this
cyclic order. Equivalently,
\[
\mu_\ob^{n_1}(2)=1,\qquad
\mu_\ob^{n_2}(3)=2,\qquad
\mu_\ob^{n_3}(1)=3.
\]
Thus the orbit lengths are encoded by the cyclic
distances between the three distinguished indices
$1,2,3$ in the permutation $\mu_\ob$.

\medskip
Consequently, to show that $\pi_W(B_\ob)$ is conjugate
to $H_*$, it suffices to show that the permutation
$\rho_\ob$ is an $N$-cycle with the same cyclic
distances between the distinguished indices $1,2,3$
as those of $\mu_\ob$.
Indeed, in this case there exists a permutation
$\tau\in S_N$ fixing $1,2,3$ such that
\[
\tau\rho_\ob\tau^{-1}=\mu_\ob.
\]
Since $\tau$ commutes with $s_0$, we obtain
\[
\tau(\rho_\ob s_0)\tau^{-1}=\mu_\ob s_0.
\]

\medskip
To compute the Coxeter projection $\pi_W(B_\ob)$,
we fix $N=n_1+n_2+n_3$ and follow the same inductive
scheme as in Section~\ref{S:MCF}.

\subsection{The Coxeter case: $n_1=n_2=1$}

Using the mapping class factorization in
Section~\ref{S:mcf11n} and the fact that $\beta_0$
commutes with $\beta_1$ and $\beta_2$, we obtain
\[
B_{(1,1,N-2)}
=\beta_{N-1}\beta_{N-2}\cdots\beta_3
\beta_2\beta_1\beta_0.
\]
Hence
\[
\pi_W(B_{(1,1,N-2)})=\rho_{(1,1,N-2)}s_0,
\]
where
\[
\rho_{(1,1,N-2)}
=(N\ N-1\ \cdots\ 3\ 2\ 1).
\]
The cyclic distances between the distinguished
indices $1,2,3$ are precisely the orbit lengths
$1,1,N-2$.

\medskip
For brevity, we write
\[
\rho_c := \rho_{(1,1,N-2)}.
\]
Throughout, the Artin lift of a product of Dehn twists
is obtained by replacing each twist with its chosen
Artin lift as in Section~\ref{SS:piT}.
The following lemmas will be useful in our subsequent
computations.

\begin{lem}\label{L:tauij}
For $1\leq i\leq j\leq N-1$, let $\tau_{i,j}$ denote the
Artin lift of
$T_{\gamma_i}T_{\gamma_{i+1}}\cdots T_{\gamma_j}$.

\begin{itemize}
\item If $i\geq 7$, then
\[
\tau_{i,j}
=\beta_{N+2-i}\beta_{N+1-i}\cdots\beta_{N+2-j},
\]
and its Coxeter projection is the cycle
\[
\pi_W(\tau_{i,j})
=(N+3-i\ \ N+2-i\ \ \cdots\ \ N+2-j).
\]

\item If $(i,j)=(6,7)$, then
\[
\pi_W(\tau_{6,7})=(N-4\ \ N-5\ \ 2).
\]

\item If $(i,j)=(4,5)$, then
\[
\pi_W(\tau_{4,5})=(N-2\ \ N-3\ \ 2).
\]
\end{itemize}
\end{lem}

\begin{lem}\label{L:a4b4}
Let $\mathcal{A}_4$ and $\mathcal{B}_4$ denote the Artin lifts of
\[
T_{\gamma_3}T_{\gamma_2}T_{\gamma_4}T_{\gamma_5}
\qquad\text{and}\qquad
T_{\gamma_6}T_{\gamma_7}T_{\gamma_3}T_{\gamma_4},
\]
respectively. Then
\[
\pi_W(\mathcal{A}_4)=(N-1\ \ N-2\ \ N-3\ \ 2\ \ 1),
\]
and
\[
\pi_W(\mathcal{B}_4)
=(N-4\ \ N-5\ \ 2)(N-2\ \ N-3\ \ 1).
\]
\end{lem}

\begin{lem}
For $k\geq 3$ with $3k\leq N$, let $\nu_k$ denote
the Artin lift of
\[
T_{\gamma_{3k-1}}T_{\gamma_{3k-4}}
T_{\gamma_{3k-3}}T_{\gamma_{3k-2}}.
\]
Then
\[
\pi_W(\nu_3)=(N-3\ \ 2\ \ N-4\ \ N-6\ \ N-5),
\]
and for $k\geq 4$,
\[
\pi_W(\nu_k)
=(N+7-3k\ \ N+6-3k\ \ N+5-3k\
\ N+3-3k\ \ N+4-3k).
\]
\end{lem}

\begin{proof}[Proof of the preceding three lemmas]
All the identities follow by direct computation using
the Coxeter projections of the chosen Artin lifts
given in Section~\ref{SS:piW}.
\end{proof}

\subsection{From $(1,1,N-2)$ to $(1,2,N-3)$}

Using the mapping class factorization in
Section~\ref{SS:mcf12n}, we have
\[
\pi_W(B_{(1,2,N-3)})
=\pi_W(B_5)\rho_c s_0\pi_W(B_6).
\]
Thus we obtain
\[
\begin{aligned}
\rho_{(1,2,N-3)}
&=\pi_W(B_6B_5)\rho_c\\
&=(N-3\ \ N-4\ \ 2)
(N\ \ N-1\ \ N-2\ \cdots\ 3\ \ 2\ \ 1)\\
&=(N\ \ N-1\ \ N-2\ \ N-4\ \cdots\
3\ \ N-3\ \ 2\ \ 1).
\end{aligned}
\]
Hence the cyclic distances between the distinguished
indices $1,2,3$ are precisely the orbit lengths
$1,2,$ and $N-3$.

\subsection{From $(1,2,N-3)$ to $(1,3,N-4)$}

Using the mapping class factorization in
Section~\ref{SSS:13}, we have
\[
\begin{aligned}
\pi_W(B_{(1,3,N-4)})
&=\pi_W(\beta_{N-3})
\pi_W(B_{(1,2,N-3)})\pi_W(\beta_{N-5})\\
&=\pi_W(\beta_{N-3}B_5)\rho_c s_0
\pi_W(B_6\beta_{N-5}).
\end{aligned}
\]
Hence we obtain
\[
\begin{aligned}
&\rho_{(1,3,N-4)}\\
&=\pi_W(B_6\beta_{N-5}\beta_{N-3}B_5)\rho_c\\
&=(N-4\ \ 2)(N-5\ \ N-4)
(N-3\ \ N-2)(N-3\ \ 2)\rho_c\\
&=(N-2\ \ N-3\ \ N-4\ \ N-5\ \ 2)
(N\ \ N-1\ \ N-2\ \cdots\ 3\ \ 2\ \ 1)\\
&=(N\ \ N-1\ \ N-3\ \ N-5\ \cdots\
3\ \ N-2\ \ N-4\ \ 2\ \ 1).
\end{aligned}
\]
Hence the cyclic distances between the distinguished
indices $1,2,3$ are precisely the orbit lengths
$1,3,$ and $N-4$.

\subsection{From $(1,k-1,m+2-k)$ to $(1,k,m+1-k)$
with $4\leq k<m/2$}

Using the mapping class factorization in
Section~\ref{SSS:1k}, for $4\leq k<m/2$ we have
\[
\pi_W(B_{(1,k,N-k-1)})
=
\pi_W(B_{(1,k-1,N-k)})
\pi_W(\tau_{2k,2k+1}).
\]
Thus, by induction, we obtain
\[
\begin{aligned}
\pi_W(B_{(1,k,N-k-1)})
&=\pi_W(\tau_{4,5})
  \pi_W(B_{(1,2,N-3)})
  \pi_W(\tau_{8,2k+1})\\
&=\pi_W(\tau_{4,5})\rho_c s_0
  \pi_W(\tau_{6,7})\pi_W(\tau_{8,2k+1}).
\end{aligned}
\]
Notice that
\[
\pi_W(\tau_{6,7})\pi_W(\tau_{8,2k+1})
=(N-4\ \ N-5\ \ \cdots\ \ N-2k+1\ \ 2).
\]
It follows that
\[
\begin{aligned}
\rho_{(1,k,N-k-1)}
&=\pi_W(\tau_{6,7})\pi_W(\tau_{8,2k+1})
  \pi_W(\tau_{4,5})\rho_c\\
&=(N-4\ \ N-5\ \ \cdots\ \ N-2k+1\ \ 2)
  (N-2\ \ N-3\ \ 2)\rho_c\\
&=(N-2\ \ N-3\ \ \cdots\ \ N-2k+1\ \ 2)\rho_c\\
&=\big(
N\ \ N-1\ \ N-3\ \ \cdots\ \ N-2k+1\ \ N-2k\ \ \cdots\ \ 4\ \ 3\\
&\hspace{1.2cm}
N-2\ \ N-4\ \ \cdots\ \ N-2k+2\ \ 2\ \ 1
\big).
\end{aligned}
\]
Hence the cyclic distances between the distinguished
indices $1,2,3$ are precisely the orbit lengths
$1,k$, and $N-k-1$.

\subsection{From $(1,m/2-1,m/2+2)$ to $(1,m/2,m/2+1)$}

Suppose $m$ is even. Using the mapping class
factorization in Section~\ref{SSS:1m2}, we have
\[
\begin{aligned}
\pi_W(B_{(1,m/2,m/2+1)})
&=\pi_W(B_3)^{-1}
\pi_W(B_{(1,m/2-1,m/2+2)})
\pi_W(\tau_{m,m+1})\pi_W(B_3)\\
&=\pi_W(B_3)^{-1}\pi_W(\tau_{4,5})
\rho_c s_0\pi_W(\tau_{6,7})
\pi_W(\tau_{8,m-1})\pi_W(\tau_{m,m+1})
\pi_W(B_3)\\
&=\pi_W(B_3)^{-1}\pi_W(\tau_{4,5})
\rho_c s_0\pi_W(\tau_{6,7})
\pi_W(\tau_{8,m+1})\pi_W(B_3).
\end{aligned}
\]
Here, we interpret $\tau_{8,m-1}$ as the identity
when $m=8$.

\medskip
Passing to a conjugate representative, we obtain
\[
\begin{aligned}
\rho_{(1,m/2,m/2+1)}
&=\pi_W(\tau_{6,7})\pi_W(\tau_{8,m+1})
\pi_W(\tau_{4,5})\rho_c\\
&=(N-2\ \ N-3\ \ \cdots\ \ 3\ \ 2)\rho_c\\
&=(N\ \ N-1\ \ N-3\ \ \cdots\ \ 5\ \ 3\
\ \ N-2\ \ N-4\ \ \cdots\ \ 4\ \ 2\ \ 1).
\end{aligned}
\]

Notice the similarity to the preceding case.
The cyclic distances between the distinguished
indices $1,2,3$ in $\rho_{(1,m/2,m/2+1)}$ are
precisely the orbit lengths $1$, $m/2$, and $m/2+1$.

\subsection{From $(1,3,N-4)$ to $(2,3,N-5)$}

Using the mapping class factorization in
Section~\ref{SSS:13to23} and the Coxeter projection
of $B_{(1,3,N-4)}$, we obtain
\[
\pi_W(B_{(2,3,N-5)})
=\pi_W(\mathcal{A}_4)\rho_c s_0\pi_W(\mathcal{B}_4).
\]
By Lemma~\ref{L:a4b4}, we have
\[
\pi_W(\mathcal{B}_4)\pi_W(\mathcal{A}_4)
=(N-1\ \ N-3\ \ N-4\ \ N-5\ \ 2\ \ N-2\ \ 1).
\]
Passing to a conjugate representative, we obtain
\[
\begin{aligned}
\rho_{(2,3,N-5)}
&=\pi_W(\mathcal{B}_4)\pi_W(\mathcal{A}_4)\rho_c\\
&=(N-1\ \ N-3\ \ N-4\ \ N-5\ \ 2\ \ N-2\ \ 1)
  (N\ \ N-1\ \ \cdots\ \ 3\ \ 2\ \ 1)\\
&=(N\ \ N-3\ \ N-5\ \ N-6\ \ \cdots\ \ 3\
   \ N-2\ \ N-4\ \ 2\ \ N-1\ \ 1).
\end{aligned}
\]
Hence the cyclic distances between the distinguished
indices $1,2,3$ are precisely the orbit lengths
$2$, $3$, and $N-5$.

\subsection{Remaining cases}

In this subsection, we use the inductive mapping class
factorizations in Sections~\ref{SSS:tokk}--\ref{SSS:tokmm}.

For the remaining cases, the following lemma will be useful.

\begin{lem}\label{L:Ck}
For $k\geq 3$ with $3k\leq N$, define
$\mathcal{C}_k\in A(E_N)$ recursively by
\[
\mathcal{C}_3:=\mathcal{B}_4\nu_3,\qquad
\mathcal{C}_{k+1}:=
\mathcal{C}_k\tau_{3k,3k+1}\nu_{k+1}.
\]
For $k=2\ell+1$ with $\ell\geq 1$, we have
\[
\begin{aligned}
\pi_W(\mathcal{C}_k)=\big(&N-2\ \ N-3\
N-4\ \ N-6\ \ \cdots\ \ N-6\ell\ \ 2\\
&N-5\ \ N-7\ \ \cdots\ \ N-(6\ell-1)\ \ 1
\big).
\end{aligned}
\]
For $k=2\ell$ with $\ell\geq 2$, we have
\[
\begin{aligned}
\pi_W(\mathcal{C}_k)
={}&(N-2\ \ N-3\ \ N-4\ \ N-6\
\ \cdots\ \ N-(6\ell-4)\ \ 1)\\
&\cdot(N-5\ \ N-7\ \ \cdots\
N-(6\ell-3)\ \ 2).
\end{aligned}
\]

Furthermore, for $j\geq 1$ with $3k+j\leq N-1$,
the cycle decomposition of
$\pi_W(\mathcal{C}_k\tau_{3k,3k+j})$ is obtained
from that of $\pi_W(\mathcal{C}_k)$ by replacing
the entry $2$ with the sequence
\[
N-3k+2\ \ N-3k+1\ \ \cdots\ \ N-3k-j+2\ \ 2.
\]
\end{lem}

\begin{proof}
Direct computation gives
\[
\pi_W(\mathcal{C}_3)
=(N-2\ \ N-3\ \ N-4\ \ N-6\ \ 2\
N-5\ \ 1).
\]
Suppose that the formula holds for $\mathcal{C}_k$,
and let $x=N-3k+3$. By the preceding lemmas,
\[
\pi_W(\tau_{3k,3k+1}\nu_{k+1})
=(x+1\ \ x-1\ \ x-3\ \ x\ \ x-2).
\]
Since $\pi_W(\mathcal{C}_k)$ takes $x$ to $2$
and $x+1$ to $1$ and fixes $x-1,x-2,x-3$,
the passage from $\mathcal{C}_k$ to
$\mathcal{C}_{k+1}$ replaces the arrows
\[
x\mapsto 2,\qquad x+1\mapsto 1
\]
with
\[
x\mapsto x-2\mapsto 1,\qquad
x+1\mapsto x-1\mapsto x-3\mapsto 2.
\]
The asserted cycle decompositions now follow
by induction.

Finally, we have
\[
\pi_W(\tau_{3k,3k+j})
=(x\ \ x-1\ \ \cdots\ \ x-j-1).
\]
Since $\pi_W(\mathcal{C}_k)$ fixes
$x-1,\dots,x-j-1$, multiplication on the right
by this cycle replaces the arrow $x\mapsto 2$ with
\[
x\mapsto x-1\mapsto\cdots\mapsto x-j-1\mapsto 2.
\]
This proves the last assertion.
\end{proof}

Recall that orbit data of the form $(2,2,n)$ are
excluded from $\Omega_2^*$. Thus the diagonal cases
$(k,k,N-2k)$ start with $k=3$, and we treat the
case $n_1=2$ separately.

\subsubsection{$n_1=2,\ n_2\geq 4$}

For $2\leq j<(N-6)/2$, we have
\[
\begin{aligned}
&\pi_W(B_{(2,2+j,N-4-j)})\\
&\qquad =
\pi_W(\mathcal{A}_4)\rho_c s_0
\pi_W(\mathcal{B}_4\tau_{8,2j+5}).
\end{aligned}
\]

By Lemmas~\ref{L:tauij}-- \ref{L:a4b4}, we have 
\[ 
\begin{aligned}
\pi_W(\mathcal{B}_4&\tau_{8,2j+5})\pi_W(\mathcal{A}_4)\\
&=\ (N-1\ \ N-3\ \ N-4\ \ N-5\ \ \cdots\ \ N-(3+2j)\ \ 2\ \ N-2\ \ 1)\\
\end{aligned}
\]
Passing to a conjugate representative, we obtain
\[ 
\begin{aligned}
&\rho_{(2, 2+j, N-4-j)} \\ &=\  \pi_W(\mathcal{B}_4\tau_{8,2j+5})\pi_W(\mathcal{A}_4)\rho_c\\
&=\  (N-1\ \ N-3\ \ N-4\ \ \cdots\ \ N-(3+2j)\ \ 2\ \ N-2\ \ 1) (N\ \ N-1\ \ \cdots\ \ 3\ \ 2\ \ 1)\\
&=\ (N\ \ N-3\ \ N-5\ \ \cdots N-(3+ 2j)\ \ N-(4+2j) \ \ \cdots \ \ 3\\&\phantom{AAA} \ \ N-2\ \ N-4\ \ \cdots N-(2+ 2j) \ \ 2\ \ N-1\ \ 1).
\end{aligned}
\]
Hence the cyclic distances between the distinguished indices $1,2,3$ are $2, 2+j$, and $N-4-j$. 

If $N$ is even, then
\[
\begin{aligned}
&\pi_W(B_{(2,(N-2)/2,(N-2)/2)})\\
&\qquad =
\pi_W(B_2^{-1}\mathcal{A}_4)\rho_c s_0
\pi_W(\mathcal{B}_4\tau_{8,N-2}B_5\beta_3).
\end{aligned}
\]
From this, we have 
\[ 
\begin{aligned}
\pi_W(\mathcal{B}_4&\tau_{8,N-2} B_5 \beta_3)\pi_W(B_2^{-1}\mathcal{A}_4)\\
&=\ (N-1\ \ N-3\ \ 1\ \ N-2\ \ N-4\ \ N-5\ \ \cdots\ \ 4\ \ 3\ \ 2)\\
\end{aligned}
\]
Passing to a conjugate representative, we obtain
\[ 
\begin{aligned}
&\rho_{(2,(N-2)/2,(N-2)/2)} \\ &=\  \pi_W(\mathcal{B}_4\tau_{8,N-2} B_5 \beta_3)\pi_W(B_2^{-1}\mathcal{A}_4)\rho_c\\
&=\ (N-1\ \ N-3\ \ 1\ \ N-2\ \ N-4\ \ N-5\ \ \cdots\ \ 4\ \ 3\ \ 2) (N\ \ N-1\ \ \cdots\ \ 3\ \ 2\ \ 1)\\
&=\ (N\ \ N-3\ \ N-5\ \ \cdots \ \ 3\ \ N-1\ \ N-4\ \ N-6\ \ \cdots 4 \ \ 2\ \ N-2\ \ 1).
\end{aligned}
\]
Hence the cyclic distances between the distinguished indices $1,2,3$ are $2, (N-2)/2$, and $(N-2)/2$. 

Thus, in both cases, $\pi_W(B_\ob)$ is conjugate
to the element of $W(E_N)$ determined by the
corresponding action on the Picard lattice.

\subsubsection{$n_1\geq 3$}

For $k\geq 3$ with $3k<N$, we have
\[
\pi_W(B_{(k,k,N-2k)})
=
\pi_W(\mathcal{A}_4)\rho_c s_0
\pi_W(\mathcal{C}_k).
\]
Furthermore, for $1\leq j<(N-3k)/2$, we have
\[
\begin{aligned}
&\pi_W(B_{(k,k+j,N-2k-j)})\\
&\qquad =
\pi_W(\mathcal{A}_4)\rho_c s_0
\pi_W(\mathcal{C}_k\tau_{3k,3k+2j-1}).
\end{aligned}
\]

If $N-k$ is even, then
\[
\begin{aligned}
&\pi_W(B_{(k,(N-k)/2,(N-k)/2)})\\
&\qquad =
\pi_W(B_2^{-1}\mathcal{A}_4)\rho_c s_0
\pi_W(\mathcal{C}_k\tau_{3k,N-2}
\beta_{N+3-3k}\beta_3).
\end{aligned}
\]

\medskip
In fact, we have
\[
\begin{aligned} 
&\rho_{(k, k, N-2k)} \\ &=\  (N \ \ N-3\ \ N-6\ \ \cdots \ \ N-(3k-3)\ \ N-(3k-2)\ \ \cdots\ \ 3\\ & \phantom{AAAA}N-2\ \ N-5\ \ \cdots \ \ N-(3k-4)\ \ 2\ \   N-1\ \ N-4\ \ \cdots\ \ N-(3k-5)\ \ 1), \end{aligned}\]
and
\[
\begin{aligned}
&\rho_{(k,k+j,N-2k-j)}\\
&=\big(
N\ \ N-3\ \ N-6\ \ \cdots\ \ N-(3k-3)\\
&\phantom{AAAA}
N-(3k-1)\ \ \cdots\ \ N-(3k-3+2j)\
N-(3k-2+2j)\ \ \cdots\ \ 3\\
&\phantom{AAAA}
N-2\ \ N-5\ \ \cdots\ \ N-(3k-4)\
N-(3k-2)\ \ \cdots\ \ N-(3k-4+2j)\ \ 2\\
&\phantom{AAAA}
N-1\ \ N-4\ \ \cdots\ \ N-(3k-5)\ \ 1
\big).
\end{aligned}
\]
If $N-k$ is even, we have
\[
\begin{aligned} &\rho_{(k, (N-k)/2, (N-k)/2)} \\ &=\  (N \ \ N-3\ \ N-6\ \ \cdots \ \ N-(3k-3)\ \ N-(3k-1)\ \  \cdots\ \ 5\ \ 3\\ 
&\phantom{AAAA}N-1\ \ N-4\ \ \cdots \ \ N-(3k-2)\ \ N-(3k)\ \ \cdots\ \ 4 \ \ 2\\  &\phantom{AAAA}N-2\ \ N-5\ \ \cdots\ \ N-(3k-4)\ \ 1). \end{aligned}\]

In each of the above cycles, the three consecutive
blocks ending at $3$, $2$, and $1$ consist of
$n_3$, $n_2$, and $n_1$ indices, respectively.
Thus the cyclic distances from $2$ to $1$, from
$3$ to $2$, and from $1$ to $3$ are precisely
$n_1$, $n_2$, and $n_3$.
Consequently, by the observation in
Section~\ref{SSS:toOrbitD}, $\pi_W(B_\ob)$ is
conjugate to the element of $W(E_N)$ representing
the corresponding action on the Picard lattice.

\medskip
Combining all the cases, we obtain the following theorem.

\begin{thm}\label{T:ArtinLift}
For each $\omega=(\ob;(1\,2\,3))\in\Omega_2^*$
with $N=n_1+n_2+n_3$, the Artin lift
$B_\ob\in A(E_N)$ constructed above satisfies
the following properties:
\begin{enumerate}
\item $\pi_T(B_\ob)=[\hat h_\ob]$
in $\mcg(\Sigma_N)$;
\item With respect to a suitable geometric basis of
  $\pic(X)$, there exists $\sigma\in S_N$ such that
  \[
  \sigma\pi_W(B_\ob)\sigma^{-1}=H_{\ob *}.
  \]
  \end{enumerate}
\end{thm}

\appendix
\section{Induced actions on the fundamental group}\label{S:action}

In this appendix, we give explicit representatives of
the outer automorphisms
\[
[\hat h_{\ob *}]\in\operatorname{Out}(\mathbb{F}_N),
\qquad \omega=(\ob;(1\,2\,3))\in\Omega_2^*,
\]
in terms of the free generators $\alpha_1,\dots,\alpha_N$,
where $N=n_1+n_2+n_3$.
We use the same numbering of the six cases as in
Section~\ref{SS:cyclicorder}.
Throughout, a formula with an empty index range is omitted.

\medskip

\noindent \textbf{Case 1: }$n_1=n_2=1, n_3=N-2 $
\[ \hat h_{(1,1,n_3)*} \ :\  \left\{ 
\begin{aligned} 
&\alpha_1 \mapsto \alpha_1 \alpha_2^{-1} \alpha_3 \alpha_6^{-1}\\
&\alpha_2 \mapsto \alpha_1 \alpha_3^{-1} \alpha_4 \alpha_6^{-1}\\
&\alpha_3 \mapsto \alpha_1\\
&\alpha_4 \mapsto \alpha_1 \alpha_6 \alpha_5^{-1} \alpha_3\\
&\alpha_5 \mapsto \alpha_1\alpha_7\alpha_6^{-1} \alpha_3\\
&\alpha_6 \mapsto \alpha_3\\
&\alpha_i \mapsto \alpha_6\alpha_{i+1}^{-1} \alpha_1^{-1} \alpha_3 \qquad i= 7, \dots, N-1\\
&\alpha_N \mapsto \alpha_6
\end{aligned}
\right.
\]

\noindent \textbf{Case 2: }$n_1=1, n_2=2, n_3=N-3 $
\[ \hat h_{(1,2,n_3)*} \ :\  \left\{ 
\begin{aligned} 
&\alpha_1 \mapsto \alpha_1 \alpha_2^{-1} \alpha_3 \alpha_5^{-1}\\
&\alpha_2 \mapsto \alpha_1 \alpha_3^{-1} \alpha_4 \alpha_5^{-1}\\
&\alpha_3 \mapsto \alpha_1\\
&\alpha_i \mapsto \alpha_1\alpha_{i+2}\alpha_5^{-1} \alpha_3 \qquad i = 4,5,6\\
&\alpha_7 \mapsto \alpha_3\\
&\alpha_i \mapsto \alpha_5\alpha_{i+1}^{-1} \alpha_1^{-1} \alpha_3 \qquad i= 8, \dots, N-1\\
&\alpha_N \mapsto \alpha_5
\end{aligned}
\right.
\]

\noindent \textbf{Case 3: }$n_1=1, 3\le n_2<n_3-1$ 
\[ \hat h_{(1,n_2,n_3)*} \ :\  \left\{ 
\begin{aligned} 
&\alpha_1 \mapsto \alpha_1 \alpha_2^{-1} \alpha_3 \alpha_4^{-1}\\
&\alpha_2 \mapsto \alpha_1 \alpha_3^{-1} \alpha_4 \alpha_5^{-1}\\
&\alpha_3 \mapsto \alpha_1\\
&\alpha_i \mapsto \alpha_1\alpha_{i+2}\alpha_4^{-1} \alpha_3 \qquad i = 4, 5, \dots, 2 n_2+1\\
&\alpha_{2 n_2+2} \mapsto \alpha_3\\
&\alpha_i \mapsto \alpha_4\alpha_{i+1}^{-1} \alpha_1^{-1} \alpha_3 \qquad i= 2 n_2+3, \dots, N-1\\
&\alpha_N \mapsto \alpha_4
\end{aligned}
\right.
\]

\noindent \textbf{Case 4: }$n_1=1, n_2=n_3 -1$  
\[ \hat h_{(1,n_3-1,n_3)*} \ :\  \left\{ 
\begin{aligned} 
&\alpha_1 \mapsto \alpha_1 \alpha_2^{-1} \alpha_3 \alpha_4^{-1}\\
&\alpha_i \mapsto \alpha_1 \alpha_3^{-1} \alpha_4 \alpha_{i+3}^{-1} \qquad i = 2,3\\
&\alpha_4 \mapsto \alpha_1\\
&\alpha_i \mapsto \alpha_1\alpha_{i+2}\alpha_4^{-1} \alpha_3 \qquad i =  5, 6 \dots, N-2\\
&\alpha_{N-1} \mapsto \alpha_3\\
&\alpha_N \mapsto \alpha_4
\end{aligned}
\right.
\]

\noindent \textbf{Case 5: }$2\le n_1\le  n_2 < n_3 $ 
\[ \hat h_{(n_1,n_2,n_3)*} \ :\  \left\{ 
\begin{aligned} 
&\alpha_i \mapsto \alpha_1 \alpha_2^{-1} \alpha_3\alpha_{i+3}^{-1} \qquad i =1, 2, \dots 3 n_1-2\\
&\alpha_{3 n_1-1} \mapsto \alpha_1\\
&\alpha_i \mapsto \alpha_1\alpha_{i+2}\alpha_3^{-1} \alpha_2 \qquad i =  3 n_1,  \dots, n_1 + 2 n_2-1\\
&\alpha_{n_1+ 2 n_2} \mapsto \alpha_2\\
&\alpha_i \mapsto \alpha_3\alpha_{i+1}^{-1}\alpha_1^{-1} \alpha_2 \qquad i =  n_1+ 2 n_2+1,  \dots, N-1\\
&\alpha_N \mapsto \alpha_3
\end{aligned}
\right.
\]

\noindent \textbf{Case 6: }$2\le n_1<  n_2 = n_3 $ 
\[ \hat h_{(n_1,n_3,n_3)*} \ :\  \left\{ 
\begin{aligned} 
&\alpha_i \mapsto \alpha_1 \alpha_2^{-1} \alpha_3\alpha_{i+3}^{-1} \qquad i =1, 2, \dots 3 n_1-1\\
&\alpha_{3 n_1} \mapsto \alpha_1\\
&\alpha_i \mapsto \alpha_1\alpha_{i+2}\alpha_3^{-1} \alpha_2 \qquad i =  3 n_1+1,  \dots, N-2\\
&\alpha_{N-1} \mapsto \alpha_2\\
&\alpha_N \mapsto \alpha_3
\end{aligned}
\right.
\]

\section*{Declaration of generative AI use}
The author used ChatGPT (OpenAI) to check the results of her own computations in finitely many cases, generate TikZ code for schematic diagrams, revise the exposition, and check grammar and spelling. The author reviewed and edited the AI-assisted content and takes full responsibility for the contents of this article.

\end{document}